\documentclass[12pt]{article}

\usepackage{fontspec, xunicode, xltxtra}  
\usepackage{mathtools}
\usepackage{amsmath,diagbox}
\usepackage{indentfirst}
\usepackage{mathrsfs}
\usepackage{amsfonts}
\usepackage{arydshln}
\usepackage{enumerate}
\usepackage{setspace}
\usepackage{amssymb,amsthm,cases}
\usepackage{amsbsy,pifont}
\usepackage{latexsym,diagbox,tabularx}
\usepackage{amsmath,amscd,bbm,multirow}
\usepackage{graphicx,epsfig,extarrows,dsfont,mathtools}
\usepackage[final,allcolors=blue,colorlinks=true]{hyperref}
\usepackage[normalem]{ulem}
\input xy
\usepackage{caption,subcaption} 
\usepackage{tikz}
\usepackage{tikz-cd}
\usetikzlibrary{decorations.pathreplacing,decorations.markings}
\usetikzlibrary{cd}
\usetikzlibrary{shapes.geometric}
\usetikzlibrary{arrows,arrows.meta}
\usetikzlibrary{graphs,positioning}
\usetikzlibrary{matrix,decorations.pathmorphing}
\usetikzlibrary{math,calc,intersections,through,angles,arrows.meta,shapes.geometric,shadows,quotes,spy,datavisualization,datavisualization.formats.functions,plotmarks}
\tikzset{every picture/.style={samples=300,smooth,line join=round,thick,>=stealth}}
\usepackage{enumerate}
\usepackage{fancyhdr}
\usepackage[sectionbib]{chapterbib}

\tikzset{
	on each segment/.style={
		decorate,
		decoration={
			show path construction,
			moveto code={},
			lineto code={
				\path [#1]
				(\tikzinputsegmentfirst) -- (\tikzinputsegmentlast);
			},
			curveto code={
				\path [#1] (\tikzinputsegmentfirst)
				.. controls
				(\tikzinputsegmentsupporta) and (\tikzinputsegmentsupportb)
				..
				(\tikzinputsegmentlast);
			},
			closepath code={
				\path [#1]
				(\tikzinputsegmentfirst) -- (\tikzinputsegmentlast);
			},
		},
	},
	mid arrow/.style={postaction={decorate,decoration={
				markings,
				mark=at position .5 with {\arrow[#1]{stealth}}
	}}},
}

\numberwithin{equation}{section}

\theoremstyle{plain}
\newtheorem{theorem}{Theorem}[section]

\newtheorem{corollary}[theorem]{Corollary}

\newtheorem{lemma}[theorem]{Lemma}

\theoremstyle{definition}
\newtheorem{definition}[theorem]{Definition}

\newtheorem{remark}[theorem]{Remark}

\newtheorem{notation}[theorem]{Notation}

\def\XXint#1#2#3{{\setbox0=\hbox{$#1{#2#3}{\int}$}
		\vcenter{\hbox{$#2#3$}}\kern-.5\wd0}}

\DeclareMathSymbol{\subseteq}{\mathrel}{symbols}{"12}
\DeclareMathSymbol{\supseteq}{\mathrel}{symbols}{"13} 
\DeclareMathSymbol{\subsetneq}{\mathrel}{AMSb}{"28}                  \DeclareMathSymbol{\supsetneq}{\mathrel}{AMSb}{"29}    

\DeclareMathSymbol{\nsubseteq}{\mathrel}{AMSb}{"2A}                  

\DeclareMathSymbol{\nsupseteq}{\mathrel}{AMSb}{"2B}

\DeclareMathDelimiter{\langle}{\mathop}{symbols}{"68}{largesymbols}{"0A}
\DeclareMathDelimiter{\rangle}{\mathclose}{symbols}{"69}{largesymbols}{"0B}

\DeclareSymbolFont{txfontsA}{U}{txmia}{m}{it}
\SetSymbolFont{txfontsA}{bold}{U}{txmia}{bx}{it}
\DeclareFontSubstitution{U}{txmia}{m}{it}
\DeclareMathSymbol{\upalpha}{\mathord}{txfontsA}{"0B}
\DeclareMathSymbol{\upbeta}{\mathord}{txfontsA}{"0C}
\DeclareMathSymbol{\upgamma}{\mathord}{txfontsA}{"0D}
\DeclareMathSymbol{\updelta}{\mathord}{txfontsA}{"0E}
\DeclareMathSymbol{\upepsilon}{\mathord}{txfontsA}{"0F}
\DeclareMathSymbol{\upzeta}{\mathord}{txfontsA}{"10}
\DeclareMathSymbol{\upeta}{\mathord}{txfontsA}{"11}
\DeclareMathSymbol{\uptheta}{\mathord}{txfontsA}{"12}
\DeclareMathSymbol{\upiota}{\mathord}{txfontsA}{"13}
\DeclareMathSymbol{\upkappa}{\mathord}{txfontsA}{"14}
\DeclareMathSymbol{\uplambda}{\mathord}{txfontsA}{"15}
\DeclareMathSymbol{\upmu}{\mathord}{txfontsA}{"16}
\DeclareMathSymbol{\upnu}{\mathord}{txfontsA}{"17}
\DeclareMathSymbol{\upxi}{\mathord}{txfontsA}{"18}
\DeclareMathSymbol{\uppi}{\mathord}{txfontsA}{"19}
\DeclareMathSymbol{\uprho}{\mathord}{txfontsA}{"1A}
\DeclareMathSymbol{\upsigma}{\mathord}{txfontsA}{"1B}
\DeclareMathSymbol{\uptau}{\mathord}{txfontsA}{"1C}
\DeclareMathSymbol{\upupsilon}{\mathord}{txfontsA}{"1D}
\DeclareMathSymbol{\upphi}{\mathord}{txfontsA}{"1E}
\DeclareMathSymbol{\upchi}{\mathord}{txfontsA}{"1F}
\DeclareMathSymbol{\uppsi}{\mathord}{txfontsA}{"20}
\DeclareMathSymbol{\upomega}{\mathord}{txfontsA}{"21}
\DeclareMathSymbol{\upvarepsilon}{\mathord}{txfontsA}{"22}
\DeclareMathSymbol{\upvartheta}{\mathord}{txfontsA}{"23}
\DeclareMathSymbol{\upvarpi}{\mathord}{txfontsA}{"24}
\DeclareMathSymbol{\upvarrho}{\mathord}{txfontsA}{"25}
\DeclareMathSymbol{\upvarsigma}{\mathord}{txfontsA}{"26}
\DeclareMathSymbol{\upvarphi}{\mathord}{txfontsA}{"27}                   

\DeclareSymbolFont{ugmL}{OMX}{mdugm}{m}{n}
\SetSymbolFont{ugmL}{bold}{OMX}{mdugm}{b}{n}
\DeclareMathAccent{\wideparen}{\mathord}{ugmL}{"F3}

\def\pt{\partial}

\def\ra{\rightarrow}

\def\s{\subseteq}

\def\e{\epsilon}

\def\ol{\overline}

\def\vp{\varphi}
\def\lg{\langle}

\def\rg{\rangle}

\def\pt{\partial}

\def\om{\omega}
\def\Om{\Omega}
\def\la{\lambda}
\def\al{\alpha}
\def\be{\beta}
\def\de{\delta}
\def\ga{\gamma}

\def\Ga{\Gamma}

\def\ts{\times}

\def\iy{\infty}

\def\f{\frac}

\def\vs{\vspace}

\def\Lra{\Leftrightarrow}

\def\Span{{\rm{span}}}

\def\df{\mathrm d}

\def\wt{\widetilde}
\def\wh{\widehat}

\def\esssup{\operatorname*{ess\ \! sup}}

\def\hra{\hookrightarrow}

\def\diag{{\rm diag}}

\def\mcA{\mathcal{A}}

\def\mcT{\mathcal{T}}

\def\mcD{\mathcal{D}}

	\def\mbT{\mathbb{T}}

	\DeclareMathOperator{\Div}{div}

	\DeclareMathOperator{\dist}{dist}

	\DeclareMathOperator{\supp}{{supp}}

	\newcommand{\R}{\mathbb R}
	\newcommand{\N}{\mathbb N}

\begin{document} 
	
	
	\title{A class of degenerate parabolic equations with degenerate boundaries and their application to observability}
	
	\author{Dong-Hui Yang, Yuanzhi Zhou\footnote{\small
			The corresponding author. Email:262111122@csu.edu.cn }\\
		{\it School of Mathematics and Statistics, Central South University}\\
		{\it Changsha 410075, P.R.China}\\}

	\maketitle{}
	\thispagestyle{empty}
	\thispagestyle{empty}
	
	\begin{abstract}
		In this paper, we investigate the well-posedness, regularity, and observability of a class of strongly degenerate parabolic equations on a finite cylinder $\Omega = \mathbb{T} \times (0,1)$, where $\mathbb{T}$ is the unit circle. The diffusion matrix is given by $A = \operatorname{diag}(1, r^\alpha)$ with $\alpha \in [1,2)$, which degenerates on the boundary $\Gamma^* = \mathbb{T} \times \{0\}$ subject to a homogeneous Neumann boundary condition, while a Dirichlet boundary condition is imposed on the non-degenerate boundary $\Gamma = \mathbb{T} \times \{1\}$. 
		
		First, we introduce appropriate weighted Sobolev spaces and prove a Hardy-type inequality to handle the strong boundary degeneracy. By establishing a weighted Green's formula, we rigorously formulate the conormal Neumann boundary condition on $\Gamma^*$. We then analyze the regularity of the corresponding degenerate elliptic problem and characterize the spectrum of the degenerate elliptic operator, which yields the existence, uniqueness, and regularity of weak solutions to the parabolic system. Finally, we derive a global Carleman estimate for the associated adjoint backward equation, from which we deduce the observability inequality.
		
		\vs{3mm}
		
		\textbf{Keywords:} Degenerate parabolic equation; Boundary degeneracy; Neumann boundary condition; Observability inequality; Carleman estimate; Weighted Sobolev space.
		
		\vs{3mm}
		
		\textbf{2020 Mathematics Subject Classification:} 35K65, 93B07, 93B05, 35B45, 35P05.
		
	\end{abstract}

	\section{Introduction}
	
	In this paper, we investigate the well-posedness and observability of the following degenerate parabolic equation:
	\begin{equation}\label{01.08.1}
		\begin{cases}
			\pt_{t}y - \Div(A\nabla y) = f, & \mbox{in } Q, \\ 
			y = 0, & \mbox{on } \Ga \ts (0,T), \\
			\f{\pt y}{\pt \nu_A} = 0, & \mbox{on } \Ga^* \ts (0,T), \\
			y(0) = y^0, & \mbox{in } \Om,
		\end{cases}
	\end{equation}
	where $\Om = \mbT \ts (0,1)$ is a finite cylinder, $\Ga = \mbT \ts \{1\}$ denotes the non-degenerate boundary, and $\Ga^* = \mbT \ts \{0\}$ denotes the degenerate boundary. Here, $T > 0$, $Q = \Om \ts (0,T)$, $y^0 \in L^2(\Om)$, $f \in L^2(Q)$, and 
	\begin{equation*}
		\mbT = \left\{x \in \R^2 \colon |x| = 1\right\}
	\end{equation*}
	is the unit circle. The diffusion matrix is given by
	\begin{equation*}
		A = \diag(1, r^\al) \mbox{ with } \al \in [1,2) \mbox{ and } z = (\theta, r) \in \Om.
	\end{equation*}
	The conormal derivative condition $\f{\pt y}{\pt \nu_A} = 0$ on $\Ga^* \ts (0,T)$ represents the weighted Neumann boundary condition, which will be rigorously formulated in Theorem \ref{01.22.T2}. For convenience, we denote
	\begin{equation*}
		w = r^\al \mbox{ and } \mcA u = -\Div(A\nabla u).
	\end{equation*}
	
	Control theory for partial differential equations (PDEs) is an important branch of mathematical control theory that originated in the 1960s. However, the controllability of uniformly parabolic equations was mainly established in the 1990s, leading to an extensive body of literature \cite{Coron,Fursikov,Komornik,Lions,Lu,Miller,Privat,Rousseau,Tenenbaum,Weiss,Yang5,Zuazua}.
	
	The controllability of degenerate parabolic equations began to develop rapidly in the 2000s; see, for instance, \cite{Alabau,Araruna,Beauchard,Buffe,Cannarsa1,Cannarsa,Guo,Liu,Yang,Yang7,Yang8,Yang4,Yang1,Yang2,Yang3,Yang6}. Unlike uniformly parabolic equations, degenerate parabolic equations suffer from a lack of regularity near the degenerate boundary. Consequently, most existing results have focused on one-dimensional cases, with only a few works addressing higher-dimensional settings \cite{Araruna,Beauchard,Cannarsa,Guo,Yang,Yang7,Yang8,Yang9,Yang4,Yang9,Yang5,Yang2,Yang3,Yang6}. By J.-L. Lions' Hilbert Uniqueness Method (HUM) \cite{Lions}, the exact null controllability of a uniformly parabolic equation is equivalent to the observability of its adjoint system. This duality principle remains valid for degenerate parabolic equations as well \cite{Yang1}.
	
	The controllability of degenerate parabolic equations with Neumann boundary conditions has previously been investigated in \cite{Cannarsa}. In the present paper, we extend this study to a two-dimensional cylindrical domain $\Om = \mbT \ts (0,1)$ under strong boundary degeneracy ($\al \in [1,2)$).
	
	The remainder of this paper is organized as follows. In Section \ref{S2}, we introduce the weighted functional spaces associated with equation \eqref{01.08.1} and prove a Hardy-type inequality in Lemma \ref{01.28.L1}. Subsequently, we derive a Green's formula for integration by parts in Section \ref{S2.2} and formulate the weighted Neumann boundary condition in Section \ref{S2.3}. To obtain boundary regularity, we investigate the existence and regularity of solutions to the corresponding degenerate elliptic equation in Section \ref{S2.4}, followed by a characterization of the spectrum of $\mcA$ in Section \ref{S2.5}. Concluding this section, we establish the well-posedness and regularity of weak solutions to equation \eqref{01.08.1}. In Section \ref{S3}, we derive a Carleman estimate for the adjoint backward equation of \eqref{01.08.1}, which directly yields the desired observability inequality.
	
	The main results of this paper are presented in Theorems \ref{01.22.T1}, \ref{01.22.T2}, \ref{01.30.T1}, and \ref{02.03.T2}.

\section{Preliminaries}\label{S2}

In this section, we introduce the weighted functional spaces and establish several preliminary results---including a Hardy-type inequality, a Green's formula, and spectral properties of the degenerate operator---that are essential for proving the well-posedness of equation \eqref{01.08.1}.

\subsection{Functional spaces}\label{S2.1}

For $z = (\theta, r) \in \Om$, we define the weighted Sobolev space
\begin{equation*}
	H^1(\Om;w) = \left\{u \in L^2(\Om) \colon \int_\Om \nabla u \cdot A\nabla u \df z < +\iy\right\}, 
\end{equation*}
where $\nabla u = (\pt_\theta u, \pt_r u)$ denotes the gradient of $u$ in the distributional sense. The inner product and the induced norm on $H^1(\Om;w)$ are given by 
\begin{equation*}
	(u,v)_{H^1(\Om;w)} = \int_\Om uv \df z + \int_\Om \nabla u \cdot A\nabla v \df z, \mbox{ and } \|u\|_{H^1(\Om;w)} = (u,u)_{H^1(\Om;w)}^{\f{1}{2}},
\end{equation*}
respectively.   

Let $\operatorname{supp} u$ denote the support of a function $u$. We define
\begin{equation}\label{01.29.2}
	\begin{split} 
		C_\Ga^\iy(\ol\Om)
		&= \left\{u \in C^\iy(\ol\Om) \colon \dist(\supp u, \Ga) > 0 \right\},\\
		H_\Ga^1(\Om)
		&= \overline{C_\Ga^\iy(\ol\Om)}^{\|\cdot\|_{H^1(\Om)}},\mbox{ and } 
		H_\Ga^1(\Om;w)
		= \overline{C_\Ga^\iy(\ol\Om)}^{\|\cdot\|_{H^1(\Om;w)}}, 
	\end{split} 
\end{equation}
and denote by $H_\Ga^{-1}(\Om;w)$ the topological dual space of $H_\Ga^1(\Om;w)$ with respect to the pivot space $L^2(\Om)$. 

Next, we define
\begin{equation*}
	H^2(\Om;w) = \left\{u \in H_\Ga^1(\Om;w) \colon \mcA u \in L^2(\Om)\right\}, 
\end{equation*}
endowed with the inner product and norm
\begin{equation*}
	(u,v)_{H^2(\Om;w)} = (u,v)_{H^1(\Om;w)} + \int_\Om (\mcA u)(\mcA v) \df z, \mbox{ and } \|u\|_{H^2(\Om;w)} = (u,u)_{H^2(\Om;w)}^{\f{1}{2}},
\end{equation*}
respectively. The domain of the operator $\mcA$ is given by
\begin{equation*}
	D(\mcA) = H^2(\Om;w).
\end{equation*}

\begin{remark}\label{01.28.R1}
	Clearly, if $u \in H_\Ga^1(\Om)$ (or $u \in H_\Ga^1(\Om;w)$), then $u = 0$ on $\Ga$ in the sense of the classical Sobolev trace, since the weight $w = r^\al$ is strictly positive near $\Ga = \mbT \ts \{1\}$.
\end{remark}

It is well known that the spaces 
\begin{equation*}
	\left(H^1(\Om;w), (\cdot,\cdot)_{H^1(\Om;w)}\right), \quad \left(H_\Ga^1(\Om;w), (\cdot,\cdot)_{H_\Ga^1(\Om;w)}\right), \quad \left(H^2(\Om;w), (\cdot,\cdot)_{H^2(\Om;w)}\right)
\end{equation*}
are Hilbert spaces; see, for example, \cite{Cavalheiro,GC,Heinonen}.

\begin{lemma}[Hardy's inequality]\label{01.28.L1}
	(1) Let $\al \in (1,2)$. Then for all $u \in H_\Ga^1(\Om;w)$, we have
	\begin{equation*}
		\int_\Om r^{\al-2} u^2 \df z \leq C \int_\Om r^\al (\pt_r u)^2 \df z, 
	\end{equation*}
	where the constant $C > 0$ depends only on $\al$. 
	
	(2) Let $\al = 1$, $\be > 0$, and $\la > 0$. Then for all $u \in H_\Ga^1(\Om;w)$, we have
	\begin{equation*}
		\la \int_\Om r^{-1+\be} u^2 \df z \leq C \int_\Om r (\pt_r u)^2 \df z,  
	\end{equation*}
	where the constant $C > 0$ depends only on $\be$ and $\la$. 
\end{lemma}

\begin{proof}
	By a standard density argument, it suffices to prove the inequalities for $u \in C_\Ga^\iy(\ol\Om)$. 
	
	(1) Assume $\al \in (1,2)$. Since $\dist(\supp u, \Ga) > 0$, we have $u(\theta, 1) = 0$ for all $\theta \in \mbT $. Using the Cauchy--Schwarz inequality and Fubini's theorem, we compute
	\begin{equation*}
		\begin{split}
			\int_\Om r^{\al-2} u^2 \df z
			&= \int_{\mbT } \int_0^1 r^{\al-2} \left|u(\theta,r) - u(\theta,1)\right|^2 \df r \df \theta \\
			&= \int_{\mbT } \int_0^1 r^{\al-2} \left(\int_r^1 \pt_s u(\theta,s) \df s\right)^2 \df r \df \theta \\
			&\leq \int_{\mbT } \int_0^1 r^{\al-2} \left(\int_r^1 s^{\f{\al+1}{2}} \left|\pt_s u(\theta,s)\right|^2 \df s\right) \left(\int_r^1 s^{-\f{\al+1}{2}} \df s\right) \df r \df \theta \\
			&\leq \f{2}{\al-1} \int_{\mbT } \int_0^1 \int_r^1 r^{\f{\al-3}{2}} s^{\f{\al+1}{2}} \left|\pt_s u(\theta,s)\right|^2 \df s \df r \df \theta \\
			&= \f{2}{\al-1} \int_{\mbT } \int_0^1 \int_0^s r^{\f{\al-3}{2}} s^{\f{\al+1}{2}} \left|\pt_s u(\theta,s)\right|^2 \df r \df s \df \theta \\
			&= \f{4}{(\al-1)^2} \int_{\mbT } \int_0^1 s^\al \left|\pt_s u(\theta,s)\right|^2 \df s \df \theta 
			= \f{4}{(\al-1)^2} \int_\Om r^\al \left|\pt_r u\right|^2 \df z,
		\end{split}
	\end{equation*}
	which yields the desired inequality with $C = \f{4}{(\al-1)^2}$.
	
	(2) Assume $\al = 1$. Since $0 < r < 1$ in $\Om$, we have $\int_\Om r u^2 \df z \leq \int_\Om u^2 \df z$, and (with $e_2  = (0,1)$)
	\begin{equation*}
		\begin{split}
			\int_\Om \left|\nabla (r u^2)\right| \df z 
			&= \int_\Om \left|u^2 e_2  + 2r u \nabla u\right| \df z \leq \int_\Om u^2 \df z + \int_\Om \left|\pt_{\theta} u\right|^2 \df z + \int_\Om r \left|\pt_r u\right|^2 \df z < +\iy.
		\end{split}
	\end{equation*}
	Moreover, because $u \in C_\Ga^\iy(\ol\Om)$ vanishes near $r = 1$ and the factor $r$ vanishes at $r = 0$, it follows that $r u^2 \in W_0^{1,1}(\Om)$. Integrating by parts and applying Young's inequality, we obtain
	\begin{equation*}
		\int_\Om u^2 \df z
		= \int_\Om \pt_r (r u^2) \df z - 2\int_\Om r u \pt_r u \df z 
		= -2\int_\Om r u \pt_r u \df z 
		\leq \f{1}{2}\int_\Om u^2 \df z + 4\int_\Om r \left|\pt_r u\right|^2 \df z,
	\end{equation*}
	which implies that 
	\begin{equation}\label{01.28.1}
		\int_\Om u^2 \df z \leq 8\int_\Om r \left|\pt_r u\right|^2 \df z. 
	\end{equation}
	
	Now let $\be > 0$ and $\la > 0$. For any $\de \in (0, \f{1}{2})$, we denote $\{\de < r < 1\} = \mbT  \ts (\de, 1)$ and $\{r = \de\} = \mbT  \ts \{\de\}$. Expanding the non-negative integral
	\begin{equation*}
		0 \leq \int_{\{\de < r < 1\}} \left(r^{\f{1}{2}} \pt_r u + r^{\f{-1+\be}{2}} u\right)^2 \df z
	\end{equation*}
	and integrating the cross term by parts with respect to $r$ (noting that $u = 0$ on $\{r=1\}$), we get
	\begin{equation*}
		\begin{split}
			0 &\leq \int_{\{\de < r < 1\}} r (\pt_r u)^2 \df z + \int_{\{\de < r < 1\}} r^{-1+\be} u^2 \df z + 2\int_{\{\de < r < 1\}} r^{\f{\be}{2}} u \pt_r u \df z \\
			&= \int_{\{\de < r < 1\}} r (\pt_r u)^2 \df z + \int_{\{\de < r < 1\}} r^{-1+\be} u^2 \df z - \int_{\{r=\de\}} \de^{\f{\be}{2}} u^2 \df \theta - \f{\be}{2} \int_{\{\de < r < 1\}} r^{-1+\f{\be}{2}} u^2 \df z. 
		\end{split}
	\end{equation*}
	Rearranging the terms yields
	\begin{equation*}
		\begin{split}
			&\int_{\{r=\de\}} \de^{\f{\be}{2}} u^2 \df \theta + \la \int_{\{\de < r < 1\}} r^{-1+\be} u^2 \df z \\
			&\leq \int_{\{\de < r < 1\}} r (\pt_r u)^2 \df z + (\la+1)\int_{\{\de < r < 1\}} r^{-1+\be} u^2 \df z - \f{\be}{2}\int_{\{\de < r < 1\}} r^{-1+\f{\be}{2}} u^2 \df z \\
			&= \int_{\{\de < r < 1\}} r (\pt_r u)^2 \df z + \int_{\{\de < r < 1\}} \left( (\la+1)r^{\f{\be}{2}} - \f{\be}{2}\right) r^{-1+\f{\be}{2}} u^2 \df z.
		\end{split}
	\end{equation*}
	Since $\be > 0$, we have $(\la+1)r^{\f{\be}{2}} - \f{\be}{2} \leq 0$ whenever $0 \leq r \leq \left(\f{\be}{2(\la+1)}\right)^{\f{2}{\be}}$. Setting
	\begin{equation*}
		A = \min\left\{1, \left(\f{\be}{2(\la+1)}\right)^{\f{2}{\be}}\right\} \in (0,1],\  C_1(\be,\la) = \sup_{r \in [A,1]} \left\{\left[(\la+1)r^{\f{\be}{2}} - \f{\be}{2}\right] r^{-1+\f{\be}{2}}\right\} < +\iy,
	\end{equation*}
	we deduce that
	\begin{equation*}
		\la \int_{\{\de < r < 1\}} r^{-1+\be} u^2 \df z \leq \int_{\{\de < r < 1\}} r (\pt_r u)^2 \df z + C_1(\be,\la) \int_{\{A < r < 1\}} u^2 \df z.
	\end{equation*}
	Letting $\de \to 0^+$ and applying the monotone convergence theorem, we obtain
	\begin{equation*}
		\la \int_\Om r^{-1+\be} u^2 \df z \leq \int_\Om r (\pt_r u)^2 \df z + C_1(\be,\la) \int_\Om u^2 \df z.
	\end{equation*}
	Combining this with \eqref{01.28.1} gives
	\begin{equation}\label{01.30.2}
		\la \int_\Om r^{-1+\be} u^2 \df z \leq C(\be,\la) \int_\Om r (\pt_r u)^2 \df z
	\end{equation}
	with $C(\be,\la) = 1 + 8C_1(\be,\la)$. This completes the proof.
\end{proof}

\begin{remark}\label{01.28.R2}
	From Lemma \ref{01.28.L1}, there exists a constant $C > 0$, depending only on $\al$ (by choosing $\be = \f{1}{2}$ and $\la = 1$ when $\al = 1$), such that for all $u \in H_\Ga^1(\Om;w)$,
	\begin{equation*}
		\int_\Om u^2 \df z \leq C \int_\Om r^\al (\pt_r u)^2 \df z \leq C \int_\Om \nabla u \cdot A\nabla u \df z.
	\end{equation*} 
	Consequently, the seminorm $\left(\int_\Om \nabla u \cdot A\nabla u \df z\right)^{\f{1}{2}}$ defines an equivalent norm on $H_\Ga^1(\Om;w)$. Throughout in this paper, we endow $H_\Ga^1(\Om;w)$ with the norm
	\begin{equation*}
		\|u\|_{H_\Ga^1(\Om;w)} = \left(\int_\Om \nabla u \cdot A\nabla u \df z\right)^{\f{1}{2}}.
	\end{equation*}
\end{remark}

\begin{lemma}\label{01.28.L2}
	The embedding $H_\Ga^1(\Om;w) \hra L^2(\Om)$ is compact. 
\end{lemma}

\begin{proof}
	Let $\{u_n\}_{n\in\N} \s H_\Ga^1(\Om;w)$ be a bounded sequence, i.e., there exists $c > 0$ such that $\|u_n\|_{H_\Ga^1(\Om;w)} \leq c$ for all $n \in \N$. By the reflexivity of the Hilbert space $H_\Ga^1(\Om;w)$, there exist a subsequence of $\{u_n\}_{n\in\N}$, still denoted by $\{u_n\}_{n\in\N}$, and an element $u^* \in H_\Ga^1(\Om;w)$ such that $u_n \ra u^*$ weakly in $H_\Ga^1(\Om;w)$. Without loss of generality, we assume that $u^* = 0$ (otherwise, we consider $u_n - u^*$, which satisfies $\|u_n - u^*\|_{H_\Ga^1(\Om;w)} \leq 2c$). We aim to show that a further subsequence converges strongly to $0$ in $L^2(\Om)$.
	
	Let $\e > 0$ be arbitrary. For any $\de \in (0, \f{1}{4})$, we estimate the integral near the degenerate boundary $\{r=0\}=\{(\theta,r)\in \ol\Om\colon r=0\}$ using Lemma \ref{01.28.L1}:
	\begin{itemize}
		\item When $\al \in (1,2)$, by Lemma \ref{01.28.L1}\,(1), we have
		\begin{equation*}
			\begin{split}
				\int_{\{0 < r < \de\}} u_n^2 \df z
				&= \int_{\{0 < r < \de\}} r^{2-\al} r^{\al-2} u_n^2 \df z \leq \de^{2-\al} \int_\Om r^{\al-2} u_n^2 \df z \\
				&\leq C \de^{2-\al} \int_\Om r^\al (\pt_r u_n)^2 \df z \leq C c^2 \de^{2-\al}.
			\end{split}
		\end{equation*}
		\item When $\al = 1$, applying Lemma \ref{01.28.L1}\,(2) with $\be = \f{1}{2}$ and $\la = 1$, we obtain
		\begin{equation*}
			\begin{split}
				\int_{\{0 < r < \de\}} u_n^2 \df z
				&= \int_{\{0 < r < \de\}} r^{\f{1}{2}} r^{-\f{1}{2}} u_n^2 \df z \leq \de^{\f{1}{2}} \int_\Om r^{-\f{1}{2}} u_n^2 \df z \\
				&\leq C \de^{\f{1}{2}} \int_\Om r (\pt_r u_n)^2 \df z \leq C c^2 \de^{\f{1}{2}}.
			\end{split}
		\end{equation*}
	\end{itemize}
	In both cases, setting $\ga = \min\{2-\al, \f{1}{2}\} > 0$, there exists a constant $C > 0$ depending only on $\al$ such that
	\begin{equation*}
		\int_{\{0 < r < \de\}} u_n^2 \df z \leq C c^2 \de^\ga \quad \mbox{for all } n \in \N.
	\end{equation*}
	
	Now we fix $\wh\de \in (0, \f{1}{4})$ sufficiently small such that $C c^2 \wh\de^\ga < \f{1}{16}\e^2$, so that $\|u_n\|_{L^2(\{0 < r < \wh\de\})} < \f{1}{4}\e$ for all $n \in \N$. On the truncated subdomain $\Om_{\wh\de} := \{\wh\de < r < 1\}$, the diffusion weight $w = r^\al \geq \wh\de^\al > 0$ is uniformly bounded away from zero. Hence, the restriction of $\{u_n\}_{n\in\N}$ to $\Om_{\wh\de}$ is bounded in the classical Sobolev space $H^1(\Om_{\wh\de})$. By the Rellich--Kondrachov compact embedding theorem, $H^1(\Om_{\wh\de}) \hra L^2(\Om_{\wh\de})$ is compact. Passing to a further subsequence (still denoted by $\{u_n\}_{n\in\N}$), we have $u_n \ra 0$ strongly in $L^2(\Om_{\wh\de})$. Thus, there exists $N_0 \in \N$ such that for all $n \geq N_0$, $\|u_n\|_{L^2(\Om_{\wh\de})} < \f{1}{4}\e$. Combining the estimates on $\{0 < r < \wh\de\}$ and $\Om_{\wh\de}$, we conclude that for all $n \geq N_0$,
	\begin{equation*}
		\|u_n\|_{L^2(\Om)} \leq \|u_n\|_{L^2(\{0 < r < \wh\de\})} + \|u_n\|_{L^2(\Om_{\wh\de})} < \f{1}{4}\e + \f{1}{4}\e = \f{1}{2}\e < \e.
	\end{equation*}
	This completes the proof.
\end{proof}

\subsection{Green's formula}\label{S2.2}

Green's formula serves as the foundation for performing integration by parts for solutions to \eqref{01.08.1}. In this subsection, we establish this formula.

We introduce the following function spaces:
\begin{equation*}
	H(\Div,\Om) = \left\{\mathbf{u} \in [L^2(\Om)]^2  \colon \Div\mathbf{u} \in L^2(\Om)\right\}
\end{equation*}
endowed with the inner product
\begin{equation*}
	(\mathbf{u},\mathbf{v})_{H(\Div,\Om)} = \int_\Om \big(\mathbf{u}\cdot\mathbf{v} + [\Div\mathbf{u}][\Div\mathbf{v}]\big)\df z,
\end{equation*}
where $\Div\mathbf{u}$ is understood in the distributional sense. Additionally, we define
\begin{equation*}
	H(\Div,\Om;w^{-1}) = \left\{\mathbf{u} \in [L^2(\Om)]^2  \colon \int_\Om \mathbf{u}\cdot A^{-1}\mathbf{u}\df z < +\iy, \ \Div\mathbf{u} \in L^2(\Om)\right\}
\end{equation*}
endowed with the inner product 
\begin{equation*}
	(\mathbf{u},\mathbf{v})_{H(\Div,\Om;w^{-1})} = \int_\Om \big(\mathbf{u}\cdot A^{-1}\mathbf{v} + [\Div\mathbf{u}][\Div\mathbf{v}]\big)\df z. 
\end{equation*}

\begin{lemma}\label{01.22.L1}
	The spaces $\left(H(\Div,\Om), (\cdot,\cdot)_{H(\Div,\Om)}\right)$ and $\left(H(\Div,\Om;w^{-1}), (\cdot,\cdot)_{H(\Div,\Om;w^{-1})}\right)$ are Hilbert spaces. 
\end{lemma}

\begin{proof}
	It is obvious that $(\cdot,\cdot)_{H(\Div,\Om)}$ and $(\cdot,\cdot)_{H(\Div,\Om;w^{-1})}$ are symmetric, positive definite bilinear forms, so $H(\Div,\Om)$ and $H(\Div,\Om;w^{-1})$ are inner product spaces. It remains to verify their completeness.
	
	First, let $\{\mathbf{u}_n\}_{n\in\N}$ be a Cauchy sequence in $H(\Div,\Om)$. By the completeness of $L^2(\Om)$, there exist $\mathbf{u}^* \in [L^2(\Om)]^2 $ and $v \in L^2(\Om)$ such that 
	\begin{equation*}
		\mathbf{u}_n \ra \mathbf{u}^* \mbox{ strongly in } [L^2(\Om)]^2   \mbox{ and }  \Div\mathbf{u}_n \ra v \mbox{ strongly in } L^2(\Om). 
	\end{equation*}
	Then, for every test function $\psi \in C_0^\iy(\Om)$, we have 
	\begin{equation*}
		\int_\Om v\psi\df z = \lim_{n\ra\iy}\int_\Om [\Div\mathbf{u}_n]\psi\df z = -\lim_{n\ra\iy}\int_\Om \mathbf{u}_n\cdot \nabla\psi\df z = -\int_\Om \mathbf{u}^*\cdot\nabla\psi\df z, 
	\end{equation*}
	which means that $v = \Div\mathbf{u}^*$ in the distributional sense, and hence $v = \Div\mathbf{u}^* \in L^2(\Om)$. Consequently, $\mathbf{u}_n \ra \mathbf{u}^*$ strongly in $H(\Div,\Om)$, proving that $H(\Div,\Om)$ is a Hilbert space. 
	
	Next, let $\{\mathbf{u}_n\}_{n\in\N}$ be a Cauchy sequence in $H(\Div,\Om;w^{-1})$. Since $0 < r < 1$ in $\Om$ and $\al \geq 1$, we have $r^{-\al} \geq 1$, which implies $\mathbf{u}\cdot A^{-1}\mathbf{u} \geq |\mathbf{u}|^2$ and thus the embedding $H(\Div,\Om;w^{-1}) \hra H(\Div,\Om)$ is continuous. Therefore, $\{\mathbf{u}_n\}_{n\in\N}$ is also a Cauchy sequence in $H(\Div,\Om)$, so there exists $\mathbf{u}^* \in H(\Div,\Om)$ such that 
	\begin{equation*}
		\mathbf{u}_n \ra \mathbf{u}^* \mbox{ strongly in } [L^2(\Om)]^2  \mbox{ and }  \Div\mathbf{u}_n \ra \Div\mathbf{u}^* \mbox{ strongly in } L^2(\Om). 
	\end{equation*}
	Meanwhile, $\{A^{-\f{1}{2}}\mathbf{u}_n\}_{n\in\N}$ is a Cauchy sequence in $[L^2(\Om)]^2 $, so $A^{-\f{1}{2}}\mathbf{u}_n \ra \mathbf{h}$ strongly in $[L^2(\Om)]^2 $ for some $\mathbf{h} \in [L^2(\Om)]^2 $. For any $\Xi \in [C_0^\iy(\Om)]^{N+1}$, since $\operatorname{supp}\Xi$ is compactly contained in $\Om$ (and hence bounded away from $\{r=0\}$), we have $A^{-\f{1}{2}}\Xi \in [C_0^\iy(\Om)]^{N+1}$. Using the symmetry of $A^{-\f{1}{2}}$, we obtain
	\begin{equation*}
		\int_\Om \mathbf{h}\cdot \Xi\df z 
		= \lim_{n\ra\iy}\int_\Om A^{-\f{1}{2}}\mathbf{u}_n\cdot \Xi\df z 
		= \lim_{n\ra\iy}\int_\Om \mathbf{u}_n\cdot A^{-\f{1}{2}}\Xi\df z 
		= \int_\Om \mathbf{u}^*\cdot A^{-\f{1}{2}}\Xi\df z 
		= \int_\Om A^{-\f{1}{2}}\mathbf{u}^*\cdot \Xi\df z.
	\end{equation*}
	By the fundamental lemma of the calculus of variations, $\mathbf{h} = A^{-\f{1}{2}}\mathbf{u}^* \in [L^2(\Om)]^2 $. Thus, $\mathbf{u}^* \in H(\Div,\Om;w^{-1})$ and $\mathbf{u}_n \ra \mathbf{u}^*$ strongly in $H(\Div,\Om;w^{-1})$. This proves that $H(\Div,\Om;w^{-1})$ is a Hilbert space. 
\end{proof}

\begin{lemma}\label{01.22.L2}
	The space $[C^\iy(\ol\Om)]^2$ is dense in $H(\Div,\Om)$. However, $[C^\iy(\ol\Om)]^2 \not\s  H(\Div,\Om;w^{-1})$. 
\end{lemma}

\begin{proof}
	First, the density of $[C^\iy(\ol\Om)]^2$ in $H(\Div,\Om)$ is a classical result; see, for example, \cite[Theorem 1, Section 2, Chapter IX, Part A]{Dautray} or \cite[Theorem 3.18]{Skrepek}.
	
	On the other hand, consider the constant vector field $\mathbf{u} = (1, 1) \in [C^\iy(\ol\Om)]^2$. Since $\al \in [1,2)$ and $\Div\mathbf{u} = 0$, we compute
	\begin{equation*}
		\|\mathbf{u}\|_{H(\Div,\Om;w^{-1})}^2 = \int_\Om \left(N + r^{-\al}\right)\df z = +\iy,
	\end{equation*}
	which shows that $\mathbf{u} \notin H(\Div,\Om;w^{-1})$. Hence, $[C^\iy(\ol\Om)]^2 \not\s  H(\Div,\Om;w^{-1})$.
\end{proof}

\begin{definition}\label{01.22.D1}
	Let $\nu = (0,-1)$ denote the outward unit normal vector to $\Om$ on $\Ga^* = \mbT \ts \{0\}$, and let $H^{-\f{1}{2}}(\Ga^*)$ be the topological dual space of $H^{\f{1}{2}}(\Ga^*)$ with respect to the pivot space $L^2(\Ga^*)$. For any smooth vector field $\mathbf{u} = (u_1,u_2) \in [C^\iy(\ol\Om)]^2$, we define its normal trace on $\Ga^*$ by
	\begin{equation*}
		\ga_\nu \mathbf{u} = \mathbf{u}\cdot\nu|_{\Ga^*} = -u_2|_{\Ga^*}.
	\end{equation*}
\end{definition}

\begin{lemma}\label{01.22.L3}
	The normal trace mapping $\ga_\nu$ defined in Definition \ref{01.22.D1} extends uniquely to a bounded linear operator from $H(\Div,\Om)$ into $H^{-\f{1}{2}}(\Ga^*)$, still denoted by $\ga_\nu$, satisfying
	\begin{equation*}
		\|\ga_\nu \mathbf{u}\|_{H^{-\f{1}{2}}(\Ga^*)} \leq C \|\mathbf{u}\|_{H(\Div,\Om)} \mbox{ for all } \mathbf{u} \in H(\Div,\Om),
	\end{equation*}
	where the constant $C > 0$ depends only on $\Om$.
\end{lemma}

\begin{proof}
	Let $\mathbf{u} \in [C^\iy(\ol\Om)]^2$ and $v \in H^{\f{1}{2}}(\Ga^*)$. By the classical Sobolev trace and extension theorem on the smooth domain $\Om$, there exists an extension $\wt v \in H_\Ga^1(\Om)$ of $v$ (i.e., $\wt v = v$ on $\Ga^*$ and $\wt v = 0$ on $\Ga$, where $H_\Ga^1(\Om)$ is defined in \eqref{01.29.2}) such that $\|\wt v\|_{H^1(\Om)} \leq C_0 \|v\|_{H^{\f{1}{2}}(\Ga^*)}$ for a constant $C_0 > 0$ depending only on $\Om$.
	
	Applying the classical divergence theorem on $\Om$ and noting that $\wt v = 0$ on $\Ga$, we obtain
	\begin{equation*}
		\begin{split}
			\left|\lg \ga_\nu \mathbf{u}, v \rg_{H^{-\f{1}{2}}(\Ga^*), H^{\f{1}{2}}(\Ga^*)}\right|
			&= \left|\int_{\Ga^*} (\mathbf{u}\cdot\nu) v \df S\right| 
			= \left|\int_\Om \mathbf{u}\cdot\nabla\wt v \df z + \int_\Om \wt v \Div\mathbf{u} \df z\right| \\
			&\leq \|\mathbf{u}\|_{[L^2(\Om)]^2} \|\nabla\wt v\|_{[L^2(\Om)]^{2}} + \|\Div\mathbf{u}\|_{L^2(\Om)} \|\wt v\|_{L^2(\Om)} \\
			&\leq \sqrt{2} \|\mathbf{u}\|_{H(\Div,\Om)} \|\wt v\|_{H^1(\Om)} \\
			&\leq \sqrt{2} C_0 \|\mathbf{u}\|_{H(\Div,\Om)} \|v\|_{H^{\f{1}{2}}(\Ga^*)}.
		\end{split}
	\end{equation*}
	Taking the supremum over all $v \in H^{\f{1}{2}}(\Ga^*)$ with $\|v\|_{H^{\f{1}{2}}(\Ga^*)} \leq 1$, we deduce that
	\begin{equation*}
		\|\ga_\nu \mathbf{u}\|_{H^{-\f{1}{2}}(\Ga^*)} \leq C \|\mathbf{u}\|_{H(\Div,\Om)}, \mbox{ for all } \mathbf{u} \in [C^\iy(\ol\Om)]^2,
	\end{equation*}
	where $C = \sqrt{2} C_0$.
	
	Now, for any $\mathbf{u} \in H(\Div,\Om)$, by Lemma \ref{01.22.L2} there exists a sequence $\{\mathbf{u}_n\}_{n\in\N} \s [C^\iy(\ol\Om)]^2$ such that $\mathbf{u}_n \ra \mathbf{u}$ strongly in $H(\Div,\Om)$ as $n \ra \iy$. Since $\ga_\nu$ is linear and bounded on $[C^\iy(\ol\Om)]^2$, $\{\ga_\nu \mathbf{u}_n\}_{n\in\N}$ is a Cauchy sequence in $H^{-\f{1}{2}}(\Ga^*)$. Thus, we may uniquely define
	\begin{equation*}
		\ga_\nu \mathbf{u} = \lim_{n\ra\iy} \ga_\nu \mathbf{u}_n  \mbox{ in } H^{-\f{1}{2}}(\Ga^*),
	\end{equation*}
	which is independent of the choice of the approximating sequence $\{\mathbf{u}_n\}_{n\in\N}$ and satisfies
	\begin{equation*}
		\|\ga_\nu \mathbf{u}\|_{H^{-\f{1}{2}}(\Ga^*)} \leq C \|\mathbf{u}\|_{H(\Div,\Om)}\mbox{ for all } \mathbf{u} \in H(\Div,\Om).
	\end{equation*}
	Clearly, the extended operator $\ga_\nu$ is linear. This completes the proof.
\end{proof}

\begin{lemma}\label{01.22.L4}
	For all $\mathbf{u} \in H(\Div,\Om)$ and all $v \in H_\Ga^1(\Om)$, we have
	\begin{equation*}
		\int_\Om \left([\Div\mathbf{u}]v + \mathbf{u}\cdot\nabla v\right)\df z = \lg \ga_\nu \mathbf{u}, v|_{\Ga^*} \rg_{H^{-\f{1}{2}}(\Ga^*), H^{\f{1}{2}}(\Ga^*)},
	\end{equation*}
	where $v|_{\Ga^*} \in H^{\f{1}{2}}(\Ga^*)$ denotes the classical Sobolev trace of $v$ on $\Ga^*$.
\end{lemma}

\begin{proof}
	By Lemma \ref{01.22.L2}, there exists a sequence $\{\mathbf{u}_n\}_{n\in\N} \s [C^\iy(\ol\Om)]^2$ such that $\mathbf{u}_n \ra \mathbf{u}$ strongly in $H(\Div,\Om)$ as $n \ra \iy$. By Lemma \ref{01.22.L3}, $\ga_\nu \mathbf{u}_n \ra \ga_\nu \mathbf{u}$ strongly in $H^{-\f{1}{2}}(\Ga^*)$. For any $v \in H_\Ga^1(\Om)$, since $v = 0$ on $\Ga$ in the trace sense (see Remark \ref{01.28.R1}), the classical divergence theorem yields
	\begin{equation*}
		\begin{split}
			\lg \ga_\nu \mathbf{u}, v|_{\Ga^*} \rg_{H^{-\f{1}{2}}(\Ga^*), H^{\f{1}{2}}(\Ga^*)}
			&= \lim_{n\ra\iy} \lg \ga_\nu \mathbf{u}_n, v|_{\Ga^*} \rg_{H^{-\f{1}{2}}(\Ga^*), H^{\f{1}{2}}(\Ga^*)} 
			= \lim_{n\ra\iy} \int_{\Ga^*} (\ga_\nu \mathbf{u}_n) v|_{\Ga^*} \df S \\
			&= \lim_{n\ra\iy} \int_\Om \left([\Div\mathbf{u}_n]v + \mathbf{u}_n\cdot\nabla v\right)\df z 
			= \int_\Om \left([\Div\mathbf{u}]v + \mathbf{u}\cdot\nabla v\right)\df z.
		\end{split}
	\end{equation*}
	This completes the proof. 
\end{proof}

For each $\de \in [0, \f{1}{8}]$, we denote
\begin{equation*}
	\Ga_\de^* = \mbT \ts \{\de\} \mbox{ and } \Om_\de = \mbT \ts (\de, 1),
\end{equation*}
with the convention that $\Ga_0^* = \Ga^*$ and $\Om_0 = \Om$. Analogously to Definition \ref{01.22.D1} and Lemma \ref{01.22.L3}, for each $\de \in [0, \f{1}{8}]$ we define the bounded linear normal trace operator
\begin{equation*}
	\ga_{\nu,\de} \colon H(\Div,\Om) \ra H^{-\f{1}{2}}(\Ga_\de^*)
\end{equation*} 
as the unique continuous extension of
\begin{equation*}
	\ga_{\nu,\de}\mathbf{u} = \mathbf{u}\cdot\nu|_{\Ga_\de^*} = -u_2|_{\Ga_\de^*} \quad \mbox{for all } \mathbf{u} = (u_1,u_2) \in [C^\iy(\ol\Om)]^2,
\end{equation*}
where $\nu = (0,-1)$ is the outward unit normal vector to $\Om_\de$ on $\Ga_\de^*$, and $\ga_{\nu,0} = \ga_\nu$.

Applying Lemma \ref{01.22.L4} on $\Om$ and $\Om_\de$ respectively (and subtracting the two identities), we obtain
\begin{equation*}
	\lg \ga_\nu \mathbf{u}, v|_{\Ga^*} \rg_{H^{-\f{1}{2}}(\Ga^*), H^{\f{1}{2}}(\Ga^*)} 
	- \lg \ga_{\nu,\de} \mathbf{u}, v|_{\Ga_\de^*} \rg_{H^{-\f{1}{2}}(\Ga_\de^*), H^{\f{1}{2}}(\Ga_\de^*)} 
	= \int_{\Om \setminus \Om_\de} \left([\Div\mathbf{u}]v + \mathbf{u}\cdot\nabla v\right)\df z
\end{equation*}
for all $\mathbf{u} \in H(\Div,\Om)$ and $v \in H_\Ga^1(\Om)$. Letting $\de \ra 0^+$ and using the absolute continuity of the Lebesgue integral, we immediately get
\begin{equation*}
	\lim_{\de \ra 0^+} \lg \ga_{\nu,\de} \mathbf{u}, v|_{\Ga_\de^*} \rg_{H^{-\f{1}{2}}(\Ga_\de^*), H^{\f{1}{2}}(\Ga_\de^*)} 
	= \lg \ga_\nu \mathbf{u}, v|_{\Ga^*} \rg_{H^{-\f{1}{2}}(\Ga^*), H^{\f{1}{2}}(\Ga^*)}
\end{equation*}
for all $\mathbf{u} \in H(\Div,\Om)$ and $v \in H_\Ga^1(\Om)$.

\begin{lemma}\label{01.22.L5}
	For every $\mathbf{u} \in H(\Div,\Om)$ and every $v \in H_\Ga^1(\Om)$, the functions
	\begin{equation*}
		f(\de; v) = \int_{\Ga_\de^*} (v|_{\Ga_\de^*})^2 \df S \quad \mbox{and} \quad g(\de; \mathbf{u}, v) = \lg \ga_{\nu,\de}\mathbf{u}, v|_{\Ga_\de^*} \rg_{H^{-\f{1}{2}}(\Ga_\de^*), H^{\f{1}{2}}(\Ga_\de^*)}
	\end{equation*}
	are continuous with respect to $\de \in [0, \f{1}{8}]$. 
\end{lemma}

\begin{proof} 
	Fix $\mathbf{u} \in H(\Div,\Om)$ and $v \in H_\Ga^1(\Om)$. For any $0 \leq \de_1 \leq \de_2 \leq \f{1}{8}$, applying Lemma \ref{01.22.L4} on $\Om_{\de_1}$ and $\Om_{\de_2}$ yields
	\begin{equation*}
		\begin{split} 
			|g(\de_1; \mathbf{u}, v) - g(\de_2; \mathbf{u}, v)|
			&= \left|\lg \ga_{\nu,\de_1} \mathbf{u}, v|_{\Ga_{\de_1}^*} \rg_{H^{-\f{1}{2}}(\Ga_{\de_1}^*), H^{\f{1}{2}}(\Ga_{\de_1}^*)} - \lg \ga_{\nu,\de_2}\mathbf{u}, v|_{\Ga_{\de_2}^*} \rg_{H^{-\f{1}{2}}(\Ga_{\de_2}^*), H^{\f{1}{2}}(\Ga_{\de_2}^*)}\right| \\
			&= \left|\int_{\Om_{\de_1}- \Om_{\de_2}} \left([\Div\mathbf{u}]v + \mathbf{u}\cdot\nabla v\right)\df z\right| \\
			&\leq \sqrt{2} \|\mathbf{u}\|_{H(\Div, \Om_{\de_1} - \Om_{\de_2})} \|v\|_{H^1(\Om_{\de_1} - \Om_{\de_2})}.
		\end{split}
	\end{equation*}
	Since $\mathbf{u} \in H(\Div,\Om)$ and $v \in H_\Ga^1(\Om)$, the right-hand side converges to $0$ as $|\de_2 - \de_1| \ra 0$ by the absolute continuity of the Lebesgue integral. Hence, $\de \mapsto g(\de; \mathbf{u}, v)$ is continuous on $[0, \f{1}{8}]$.
	
	Finally, to prove the continuity of $f(\de; v)$, consider the auxiliary vector field $\mathbf{u}_0 = (0, -v) \in H(\Div,\Om)$. Since $v|_{\Ga_\de^*} \in H^{\f{1}{2}}(\Ga_\de^*) \s L^2(\Ga_\de^*)$ and $\ga_{\nu,\de}\mathbf{u}_0 = -(-v|_{\Ga_\de^*}) = v|_{\Ga_\de^*}$ in $L^2(\Ga_\de^*)$ for every $\de \in [0, \f{1}{8}]$, we have
	\begin{equation*}
		f(\de; v) = \int_{\Ga_\de^*} (v|_{\Ga_\de^*})^2 \df S = \lg \ga_{\nu,\de}\mathbf{u}_0, v|_{\Ga_\de^*} \rg_{H^{-\f{1}{2}}(\Ga_\de^*), H^{\f{1}{2}}(\Ga_\de^*)} = g(\de; \mathbf{u}_0, v)
	\end{equation*}
	for all $\de \in [0, \f{1}{8}]$. Therefore, the continuity of $f(\cdot\,; v)$ on $[0, \f{1}{8}]$ follows directly from that of $g(\cdot\,; \mathbf{u}_0, v)$. This completes the proof.
\end{proof}

In the following, we aim to establish the weighted Green's formula for $\mathbf{u} \in H(\Div,\Om;w^{-1})$ and $v \in H_\Ga^1(\Om;w)$, namely, 
\begin{equation*}
	\int_\Om \left([\Div\mathbf{u}]v + \mathbf{u}\cdot\nabla v\right)\df z = 0. 
\end{equation*}
To this end, we define the mapping
\begin{equation}\label{01.22.1}
	\mcT_w \colon H(\Div,\Om;w^{-1}) \ts H_\Ga^1(\Om;w) \ra \R, \qquad \mcT_w(\mathbf{u},v) = \int_\Om \left([\Div\mathbf{u}]v + \mathbf{u}\cdot\nabla v\right)\df z.
\end{equation} 

\begin{lemma}\label{01.22.L6}
	The mapping $\mcT_w$ is a bounded bilinear form. 
\end{lemma}

\begin{proof}
	It is obvious that $\mcT_w$ is a bilinear form. For each $\mathbf{u} \in H(\Div,\Om;w^{-1})$ and every $v \in H_\Ga^1(\Om;w)$, noting that $\mathbf{u}\cdot\nabla v = (A^{-\f{1}{2}}\mathbf{u}) \cdot (A^{\f{1}{2}}\nabla v)$, we apply the Cauchy--Schwarz inequality and Remark \ref{01.28.R2} to obtain
	\begin{equation*}
		\begin{split}
			\left|\mcT_w(\mathbf{u},v)\right|
			&= \left|\int_\Om \left([\Div\mathbf{u}]v + \mathbf{u}\cdot\nabla v\right)\df z\right| \\
			&\leq \left(\int_\Om [\Div\mathbf{u}]^2\df z\right)^{\f{1}{2}} \left(\int_\Om v^2\df z\right)^{\f{1}{2}} + \left(\int_\Om \mathbf{u}\cdot A^{-1}\mathbf{u}\df z\right)^{\f{1}{2}} \left(\int_\Om \nabla v\cdot A\nabla v\df z\right)^{\f{1}{2}} \\
			&\leq C \|\mathbf{u}\|_{H(\Div,\Om;w^{-1})} \|v\|_{H_\Ga^1(\Om;w)}, 
		\end{split}
	\end{equation*}
	where the constant $C > 0$ depends only on $\al$. Hence, $\mcT_w$ is a bounded bilinear form. This completes the proof. 
\end{proof}

\begin{theorem}\label{01.22.T1}
	For every $\mathbf{u} \in H(\Div,\Om;w^{-1})$, we have
	\begin{equation*}
		\mcT_w(\mathbf{u},v) = 0 \mbox{ for all } v \in H_\Ga^1(\Om;w). 
	\end{equation*}
\end{theorem}

\begin{proof}
	First, let $\mathbf{u} = (u_1, u_2) \in [C^\iy(\ol\Om)]^2$ and $v \in C_\Ga^\iy(\ol\Om)$. For any $0 < \de_1 \leq \de_2 \leq \f{1}{8}$, applying the Cauchy-Schwarz inequality on $\Ga_\de^* = \mbT \ts \{\de\}$ (whose surface measure $|\Ga_\de^*| = |\mbT|$ is independent of $\de$), we compute
	\begin{equation*}
		\begin{split}
			\int_{\de_1}^{\de_2} \f{1}{\de} g(\de; \mathbf{u}, v)^2 \df \de
			&= \int_{\de_1}^{\de_2} \f{1}{\de} \lg \ga_{\nu,\de}\mathbf{u}, v|_{\Ga_\de^*} \rg_{H^{-\f{1}{2}}(\Ga_\de^*), H^{\f{1}{2}}(\Ga_\de^*)}^2 \df \de 
			= \int_{\de_1}^{\de_2} \f{1}{\de} \left(\int_{\Ga_\de^*} (\mathbf{u}\cdot\nu) v \df S\right)^2 \df \de \\
			&\leq |\mbT| \int_{\de_1}^{\de_2} \int_{\Ga_\de^*} \f{1}{\de} u_2^2 v^2 \df S \df \de 
			\leq C \|v\|_{L^\iy(\Om)}^2 \int_{\Om_{\de_1} - \Om_{\de_2}} r^{-1} u_2^2 \df z,
		\end{split}
	\end{equation*}
	where $C = |\mbT| > 0$. 
	
	Now, let $\mathbf{u} \in H(\Div,\Om)$. By Lemma \ref{01.22.L2}, there exists a sequence $\{\mathbf{u}_n\}_{n\in\N} \s [C^\iy(\ol\Om)]^2$ such that $\mathbf{u}_n \ra \mathbf{u}$ strongly in $H(\Div,\Om)$ as $n \ra \iy$. By the boundedness of the normal trace operator $\ga_{\nu,\de}$ (see Lemma \ref{01.22.L3}), we have $g(\de; \mathbf{u}_n, v) \ra g(\de; \mathbf{u}, v)$ for every $\de \in [\de_1, \de_2]$. Applying Fatou's lemma and noting that $r^{-1} = r^{\al-1} r^{-\al} \leq r^{-\al}$ for all $r \in (0,1)$ and $\al \in [1,2)$, we obtain
	\begin{equation*}
		\begin{split}
			\int_{\de_1}^{\de_2} \f{1}{\de} g(\de; \mathbf{u}, v)^2 \df \de 
			&\leq \liminf_{n\ra\iy} \int_{\de_1}^{\de_2} \f{1}{\de} g(\de; \mathbf{u}_n, v)^2 \df \de\leq C \|v\|_{L^\iy(\Om)}^2 \liminf_{n\ra\iy} \int_{\Om_{\de_1} - \Om_{\de_2}} r^{-1} u_{n,2}^2 \df z \\
			&= C \|v\|_{L^\iy(\Om)}^2 \int_{\Om_{\de_1} - \Om_{\de_2}} r^{-1} u_2^2 \df z 
			\leq C \|v\|_{L^\iy(\Om)}^2 \int_{\Om_{\de_1} - \Om_{\de_2}} \mathbf{u}\cdot A^{-1}\mathbf{u} \df z.
		\end{split}
	\end{equation*}
	In particular, for any $\mathbf{u} \in H(\Div,\Om;w^{-1})$ and $v \in C_\Ga^\iy(\ol\Om)$, letting $\de_1 \ra 0^+$ yields
	\begin{equation*}
		\int_0^{\de_2} \f{1}{\de} g(\de; \mathbf{u}, v)^2 \df \de 
		\leq C \|v\|_{L^\iy(\Om)}^2 \|\mathbf{u}\|_{H(\Div,\Om;w^{-1})}^2 < +\iy.
	\end{equation*}
	Since $\de \mapsto g(\de; \mathbf{u}, v)$ is continuous on $[0, \f{1}{8}]$ by Lemma \ref{01.22.L5}, we must have $g(0; \mathbf{u}, v) = 0$ (otherwise, $|g(\de; \mathbf{u}, v)| \geq \f{1}{2}|g(0; \mathbf{u}, v)| > 0$ on $(0, \de_0]$ for some $\de_0 \in (0, \de_2]$, which would imply $\int_0^{\de_0} \f{1}{\de} g(\de; \mathbf{u}, v)^2 \df \de = +\iy$, a contradiction). 
	
	Consequently, by Lemma \ref{01.22.L4}, we deduce that
	\begin{equation*}
		\mcT_w(\mathbf{u}, v) = g(0; \mathbf{u}, v) = 0, \mbox{ for all } \mathbf{u} \in H(\Div,\Om;w^{-1}) \mbox{ and } v \in C_\Ga^\iy(\ol\Om).
	\end{equation*}
	Finally, since $C_\Ga^\iy(\ol\Om)$ is dense in $H_\Ga^1(\Om;w)$ by definition \eqref{01.29.2} and $\mcT_w(\mathbf{u}, \cdot)$ is continuous on $H_\Ga^1(\Om;w)$ by Lemma \ref{01.22.L6}, we conclude that
	\begin{equation*}
		\mcT_w(\mathbf{u}, v) = 0 \quad \mbox{for all } \mathbf{u} \in H(\Div,\Om;w^{-1}) \mbox{ and } v \in H_\Ga^1(\Om;w).
	\end{equation*}
	This completes the proof. 
\end{proof}

\subsection{Neumann boundary condition}\label{S2.3}

The following theorem shows that the homogeneous Neumann boundary condition $\f{\pt y}{\pt\nu_A} = 0$ on $\Ga^* \ts (0,T)$ arises naturally in the weak and strong formulations of equation \eqref{01.08.1} due to the strong degeneracy $\al \in [1,2)$. This behavior differs fundamentally from the classical Neumann boundary condition for uniformly parabolic equations, where boundary conditions must be prescribed explicitly.

\begin{theorem}\label{01.22.T2}
	The following assertions hold:
	
	(i) The inclusion
		\begin{equation*}
			H(\Div,\Om;w^{-1}) \s \ker\ga_\nu = \left\{\mathbf{u} \in H(\Div,\Om) \colon \ga_\nu\mathbf{u} = 0\right\}
		\end{equation*}
		holds.
		
		(ii) Suppose $u \in H^2(\Om;w)$. Then $\f{\pt u}{\pt\nu_A} := \ga_\nu(A\nabla u) = 0$ on $\Ga^*$ in the sense of $H^{-\f{1}{2}}(\Ga^*)$. Furthermore, for all $u \in H^2(\Om;w)$ and $v \in H_\Ga^1(\Om;w)$, we have the integration by parts formula
		\begin{equation*}
			-\int_\Om [\Div(A\nabla u)]v \df z = \int_\Om \nabla v \cdot A\nabla u \df z. 
		\end{equation*} 
\end{theorem}

\begin{proof}
	(i) Let $\mathbf{u} \in H(\Div,\Om;w^{-1})$. Since $H(\Div,\Om;w^{-1}) \hra H(\Div,\Om)$ and $C_\Ga^\iy(\ol\Om) \s H_\Ga^1(\Om) \cap H_\Ga^1(\Om;w)$, combining Lemma \ref{01.22.L4} and Theorem \ref{01.22.T1} yields
	\begin{equation*}
		\lg \ga_\nu \mathbf{u}, v|_{\Ga^*} \rg_{H^{-\f{1}{2}}(\Ga^*), H^{\f{1}{2}}(\Ga^*)} = \mcT_w(\mathbf{u},v) = 0 \quad \mbox{for all } v \in C_\Ga^\iy(\ol\Om).
	\end{equation*}
	For any $\phi \in C^\iy(\Ga^*)$, choosing a smooth cutoff function $\eta \in C^\iy([0,1])$ with $\eta(0) = 1$ and $\operatorname{supp}\eta \s [0, \f{1}{2}]$, the function $v(\theta,r) := \phi(\theta)\eta(r)$ belongs to $C_\Ga^\iy(\ol\Om)$ and satisfies $v|_{\Ga^*} = \phi$. Consequently,
	\begin{equation*}
		\lg \ga_\nu \mathbf{u}, \phi \rg_{H^{-\f{1}{2}}(\Ga^*), H^{\f{1}{2}}(\Ga^*)} = 0 \quad \mbox{for all } \phi \in C^\iy(\Ga^*).
	\end{equation*}
	Since $C^\iy(\Ga^*)$ is dense in $H^{\f{1}{2}}(\Ga^*)$, it follows that $\ga_\nu\mathbf{u} = 0$ in $H^{-\f{1}{2}}(\Ga^*)$, i.e., $\mathbf{u} \in \ker\ga_\nu$.
	
	(ii) Let $u \in H^2(\Om;w)$. By the definition of $H^2(\Om;w)$, we have $u \in H_\Ga^1(\Om;w)$ and $\Div(A\nabla u) = -\mcA u \in L^2(\Om)$. Moreover, since $0 < r < 1$ in $\Om$ and $\al \geq 1$, we have $r^{2\al} \leq r^\al$, which gives
	\begin{equation*}
		\int_\Om |A\nabla u|^2 \df z = \int_\Om \left(|\nabla_\theta u|^2 + r^{2\al}(\pt_r u)^2\right)\df z \leq \int_\Om \nabla u \cdot A\nabla u \df z < +\iy,
	\end{equation*}
	and
	\begin{equation*}
		\int_\Om (A\nabla u) \cdot A^{-1}(A\nabla u) \df z = \int_\Om \nabla u \cdot A\nabla u \df z < +\iy.
	\end{equation*}
	Thus, $A\nabla u \in H(\Div,\Om;w^{-1})$. Applying assertion (i) immediately yields $\f{\pt u}{\pt \nu_A} = \ga_\nu(A\nabla u) = 0$ on $\Ga^*$.
	
	Finally, for any $u \in H^2(\Om;w)$ and $v \in H_\Ga^1(\Om;w)$, since $A\nabla u \in H(\Div,\Om;w^{-1})$, Theorem \ref{01.22.T1} implies that
	\begin{equation*}
		\mcT_w(A\nabla u, v) = \int_\Om \left([\Div(A\nabla u)]v + (A\nabla u)\cdot\nabla v\right)\df z = 0,
	\end{equation*}
	which rearranges to
	\begin{equation*}
		-\int_\Om [\Div(A\nabla u)]v \df z = \int_\Om \nabla v \cdot A\nabla u \df z. 
	\end{equation*}
	This completes the proof.
\end{proof}

\subsection{Existence and regularity for the degenerate elliptic equation}\label{S2.4}

Consider the following degenerate elliptic boundary value problem:
\begin{equation}\label{01.30.1}
	\begin{cases}
		\mcA u = g, & \mbox{in } \Om, \\
		u = 0, & \mbox{on } \Ga, \\
		\f{\pt u}{\pt \nu_A} = 0, & \mbox{on } \Ga^*, 
	\end{cases}
\end{equation}
where $g \in L^2(\Om)$. 

\begin{definition}\label{01.30.D1}
	A function $u \in H_\Ga^1(\Om;w)$ is called a weak solution to \eqref{01.30.1} if
	\begin{equation*}
		\int_\Om \nabla u \cdot A\nabla v \df z = \int_\Om g v \df z \quad \mbox{for all } v \in H_\Ga^1(\Om;w). 
	\end{equation*}
\end{definition}

Note that by Theorem \ref{01.22.T2}\,(ii), any weak solution $u \in H_\Ga^1(\Om;w)$ satisfying $\mcA u \in L^2(\Om)$ belongs to $D(\mcA)$ and automatically satisfies the conormal Neumann boundary condition $\f{\pt u}{\pt\nu_A} = 0$ on $\Ga^*$ in the sense of $H^{-\f{1}{2}}(\Ga^*)$.

\begin{lemma}\label{01.30.L1}
	For every $g \in L^2(\Om)$, the degenerate elliptic problem \eqref{01.30.1} admits a unique weak solution $u \in H_\Ga^1(\Om;w)$. Moreover, $u \in D(\mcA)$ and 
	\begin{equation}\label{02.02.1}
		\int_\Om \nabla u \cdot A\nabla u \df z \leq C \int_\Om g^2 \df z, 
	\end{equation}
	where the constant $C > 0$ depends only on $\al$. 
\end{lemma}

\begin{proof}
	Define the bilinear form $B \colon H_\Ga^1(\Om;w) \ts H_\Ga^1(\Om;w) \ra \R$ by
	\begin{equation*}
		B[u,v] = \int_\Om \nabla u \cdot A\nabla v \df z,  \mbox{ for all } u,v \in H_\Ga^1(\Om;w).
	\end{equation*}
	By the Cauchy-Schwarz inequality and Remark \ref{01.28.R2}, $B[\cdot,\cdot]$ is continuous and coercive on $H_\Ga^1(\Om;w)$, since
	\begin{equation*} 
		|B[u,v]| \leq \|u\|_{H_\Ga^1(\Om;w)} \|v\|_{H_\Ga^1(\Om;w)} \mbox{ and }  B[u,u] = \|u\|_{H_\Ga^1(\Om;w)}^2, \mbox{ for all } u,v \in H_\Ga^1(\Om;w).
	\end{equation*}
	Furthermore, for any $g \in L^2(\Om)$, the linear functional $\ell(v) := \int_\Om g v \df z$ is bounded on $H_\Ga^1(\Om;w)$; indeed, by Remark \ref{01.28.R2},
	\begin{equation*} 
		|\ell(v)| = \left|\int_\Om g v \df z\right| \leq \|g\|_{L^2(\Om)} \|v\|_{L^2(\Om)} \leq C_0 \|g\|_{L^2(\Om)} \|v\|_{H_\Ga^1(\Om;w)},\mbox{ for all } v \in H_\Ga^1(\Om;w),
	\end{equation*}
	where $C_0 > 0$ depends only on $\al$. By the Lax-Milgram theorem, there exists a unique $u \in H_\Ga^1(\Om;w)$ satisfying $B[u,v] = \ell(v)$ for all $v \in H_\Ga^1(\Om;w)$, which is the unique weak solution to \eqref{01.30.1}.
	
	In particular, taking test functions $v \in C_0^\iy(\Om) \s H_\Ga^1(\Om;w)$ in Definition \ref{01.30.D1} shows that $\mcA u = -\Div(A\nabla u) = g \in L^2(\Om)$ in the distributional sense. By the definition of $H^2(\Om;w)$ and $D(\mcA)$, it follows that $u \in H^2(\Om;w) = D(\mcA)$. 
	
	Finally, taking $v = u$ in Definition \ref{01.30.D1} and applying the above estimate for $\ell(u)$ together with Young's inequality (or dividing both sides by $\|u\|_{H_\Ga^1(\Om;w)}$), we obtain
	\begin{equation*}
		\int_\Om \nabla u \cdot A\nabla u \df z = \int_\Om g u \df z \leq C_0 \|g\|_{L^2(\Om)} \|u\|_{H_\Ga^1(\Om;w)},
	\end{equation*}
	which yields \eqref{02.02.1} with $C = C_0^2$. This completes the proof. 
\end{proof}

\begin{theorem}\label{02.01.T1}
	Let $g \in L^2(\Om)$, and let $u \in D(\mcA)$ be the unique weak solution to \eqref{01.30.1} given by Lemma \ref{01.30.L1}. Then
	\begin{equation*}
		\pt_{\theta\theta} u \in L^2(\Om), \quad r^{\f{\al}{2}}\pt_{\theta r} u \in L^2(\Om),  \mbox{ and }  r^{1+\f{\al}{2}}\pt_{rr} u \in L^2(\Om). 
	\end{equation*}
\end{theorem}

\begin{proof}
	For any $h \neq 0$, we define the difference quotient in the $\theta$-direction by
	\begin{equation*}
		D_\theta^h u(\theta,r) = \f{u(\theta + h , r) - u(\theta,r)}{h}.
	\end{equation*}
	Since $\mbT$ has no boundary and the weight $w = r^\al$ is independent of $\theta$, for any $h \in (0, \f{1}{8})$ the function
	\begin{equation*}
		v = -D_\theta^{-h} D_\theta^h u
	\end{equation*}
	belongs to $H_\Ga^1(\Om;w)$. Using $v$ as a test function in Definition \ref{01.30.D1}, we obtain
	\begin{equation*}
		A_1 := \int_\Om \nabla u \cdot A\nabla v \df z = \int_\Om g v \df z =: A_2. 
	\end{equation*}
	
	Recall the standard properties of difference quotients on $\Om$:
	\begin{equation*}
		D_\theta^h \nabla u = \nabla D_\theta^h u \quad \mbox{and} \quad \int_\Om \psi_1 D_\theta^{-h}\psi_2 \df z = -\int_\Om (D_\theta^h \psi_1) \psi_2 \df z.
	\end{equation*}
	Applying these identities to $A_1$ yields
	\begin{equation*}
		\begin{split}
			A_1
			&= \int_\Om \nabla u \cdot A\nabla \left(-D_\theta^{-h} D_\theta^h u\right)\df z 
			= -  \int_\Om (\pt_{\theta} u) D_\theta^{-h}\left(D_\theta^h \pt_{\theta_j} u\right)\df z - \int_\Om r^\al (\pt_r u) D_\theta^{-h}\left(D_\theta^h \pt_r u\right)\df z \\
			&=  \int_\Om \left(D_\theta^h \pt_{\theta} u\right)^2 \df z + \int_\Om r^\al \left(D_\theta^h \pt_r u\right)^2 \df z.
		\end{split}
	\end{equation*}
	
	On the other hand, by Young's inequality and the standard $L^2$-estimate for difference quotients (see, e.g., \cite[Theorem 3\,(i), Section 5.8.2]{Evans}), we estimate $A_2$ as
	\begin{equation*}
		\begin{split}
			A_2
			&= -\int_\Om g \, D_\theta^{-h}\left(D_\theta^h u\right)\df z 
			\leq \f{1}{2}\int_\Om g^2 \df z + \f{1}{2}\int_\Om \left|D_\theta^{-h}\left(D_\theta^h u\right)\right|^2 \df z \\
			&\leq \f{1}{2}\int_\Om g^2 \df z + \f{1}{2}\int_\Om \left|\pt_{\theta}\left(D_\theta^h u\right)\right|^2 \df z 
			= \f{1}{2}\int_\Om g^2 \df z + \f{1}{2}\int_\Om \left(D_\theta^h \pt_{\theta} u\right)^2 \df z.
		\end{split}
	\end{equation*}
	Combining the identity for $A_1$ with the upper bound for $A_2$ and absorbing $\f{1}{2}\int_\Om (D_\theta^h \pt_{\theta} u)^2 \df z$ into the left-hand side, we obtain
	\begin{equation*}
		\f{1}{2} \int_\Om \left(D_\theta^h \pt_{\theta} u\right)^2 \df z + \int_\Om r^\al \left(D_\theta^h \pt_r u\right)^2 \df z \leq \f{1}{2}\int_\Om g^2 \df z,  \mbox{ for all } h \in \left(0, \f{1}{8}\right).
	\end{equation*}
	Since the right-hand side is independent of $h$, it follows from \cite[Theorem 3\,(ii), Section 5.8.2]{Evans} (applied to $\pt_{\theta} u$ and $r^{\f{\al}{2}}\pt_r u$, noting that $D_\theta^h(r^{\f{\al}{2}}\pt_r u) = r^{\f{\al}{2}} D_\theta^h\pt_r u$) that $\pt_{\theta} u, r^{\f{\al}{2}}\pt_r u \in H^1_{\Ga}(\Om)$ and
	\begin{equation*}
		\f{1}{2} \int_\Om \left(\pt_{\theta\theta} u\right)^2 \df z + \int_\Om r^\al \left(\pt_{\theta r} u\right)^2 \df z \leq \f{1}{2}\int_\Om g^2 \df z.
	\end{equation*}
	In particular, $\pt_{\theta\theta} u \in L^2(\Om)$ and $r^{\f{\al}{2}}\pt_{\theta r} u \in L^2(\Om)$.
	
	Finally, since $\mcA u = -\Div(A\nabla u) = g$ in the distributional sense, we have
	\begin{equation*}
		- \pt_{\theta\theta} u - \pt_r\left(r^\al \pt_r u\right) = g,  \mbox{ in } \mcD'(\Om).
	\end{equation*}
	Because $g \in L^2(\Om)$ and $\pt_{\theta\theta} u \in L^2(\Om)$, we deduce that $\pt_r(r^\al \pt_r u) \in L^2(\Om)$. Moreover, since $\al \in [1,2)$ implies $1 - \f{\al}{2} > 0$, we have $r^{1-\f{\al}{2}} \in L^\iy(\Om)$, and the identity
	\begin{equation*}
		r^{1-\f{\al}{2}}\pt_r\left(r^\al \pt_r u\right) = \al r^{\f{\al}{2}}\pt_r u + r^{1+\f{\al}{2}}\pt_{rr} u
	\end{equation*}
	holds in the distributional sense. Since $r^{1-\f{\al}{2}}\pt_r(r^\al \pt_r u) \in L^2(\Om)$ and $r^{\f{\al}{2}}\pt_r u \in L^2(\Om)$ (as $u \in H_\Ga^1(\Om;w)$), we conclude that $r^{1+\f{\al}{2}}\pt_{rr} u \in L^2(\Om)$. This completes the proof. 
\end{proof}

\begin{lemma}\label{02.02.L1}
	Let $u \in D(\mcA)$ be the weak solution to \eqref{01.30.1} with $g \in L^2(\Om)$. Then, for any $\e \in (0, \f{2-\al}{4})$, we have 
	\begin{equation*}
		r^{\f{\al}{2}} u^2 \in W^{1,1}(\Om), \quad r^{\f{\al}{2}+\e} u \in H^1(\Om), \quad r u^2 = r u = 0,  \mbox{ on } \Ga^*, 
	\end{equation*} 
	and 
	\begin{equation*}
		r(\nabla u \cdot A\nabla u) \in W^{1,1}(\Om), \quad r(\nabla u \cdot A\nabla u) = 0,  \mbox{ on } \Ga^*. 
	\end{equation*}
\end{lemma}

\begin{proof}
	Throughout the proof, $C > 0$ denotes a generic constant depending only on $\al$ and $\e$.
	
	(1) Since $0 < r < 1$ in $\Om$, we have $\int_\Om r^{\f{\al}{2}} u^2 \df z \leq \int_\Om u^2 \df z < +\iy$. Computing the weak gradient of $r^{\f{\al}{2}} u^2$ and applying Young's inequality, Lemma \ref{01.28.L1} (taking $\be = \f{1}{2}$ when $\al = 1$, since $\f{\al}{2} - 1 = -\f{1}{2}$), and Remark \ref{01.28.R2}, we obtain
	\begin{equation*}
		\begin{split}
			\int_\Om \left|\nabla \left(r^{\f{\al}{2}} u^2\right)\right|\df z
			&\leq \f{\al}{2} \int_\Om r^{\f{\al}{2}-1} u^2 \df z + 2\int_\Om r^{\f{\al}{2}} |u| |\nabla u| \df z \\
			&\leq C \int_\Om r^{\f{\al}{2}-1} u^2 \df z + C \int_\Om u^2 \df z + C \int_\Om \nabla u \cdot A\nabla u \df z \\
			&\leq C \int_\Om \nabla u \cdot A\nabla u \df z < +\iy, 
		\end{split}
	\end{equation*}
	since $r^{\f{\al}{2}} |\nabla u| \leq (\nabla u \cdot A\nabla u)^{\f{1}{2}}$ for $\al \geq 1$. Thus, $r^{\f{\al}{2}} u^2 \in W^{1,1}(\Om)$. By the classical Sobolev trace theorem, $r^{\f{\al}{2}} u^2|_{\Ga^*} \in L^1(\Ga^*)$. Since $\al \in [1,2)$ implies $1 - \f{\al}{2} > 0$, it follows that $r u^2 = r^{1-\f{\al}{2}} \left(r^{\f{\al}{2}} u^2\right) = 0$ on $\Ga^*$ in the trace sense.
	
	(2) Let $\e \in (0, \f{2-\al}{4})$. Clearly, $\int_\Om \left(r^{\f{\al}{2}+\e} u\right)^2 \df z \leq \int_\Om u^2 \df z < +\iy$. Moreover, since $\al + 2\e \in (\al, 2)$ (so $\al + 2\e - 2 > \al - 2$ when $\al > 1$, and $\al + 2\e - 2 = -1 + 2\e$ when $\al = 1$), applying Lemma \ref{01.28.L1} (with $\be = 2\e$ when $\al = 1$) and Remark \ref{01.28.R2} yields
	\begin{equation*}
		\begin{split} 
			\int_\Om \left|\nabla \left(r^{\f{\al}{2}+\e} u\right)\right|^2 \df z
			&\leq C \int_\Om r^{\al+2\e} |\nabla_\theta u|^2 \df z + C \int_\Om r^{\al+2\e} (\pt_r u)^2 \df z + C \int_\Om r^{\al+2\e-2} u^2 \df z \\
			&\leq C \int_\Om \nabla u \cdot A\nabla u \df z < +\iy. 
		\end{split} 
	\end{equation*}
	Hence, $r^{\f{\al}{2}+\e} u \in H^1(\Om)$, and its trace on $\Ga^*$ belongs to $H^{\f{1}{2}}(\Ga^*) \s L^2(\Ga^*)$. Because $1 - \f{\al}{2} - \e > 0$, we deduce that $r u = r^{1-\f{\al}{2}-\e}\left(r^{\f{\al}{2}+\e} u\right) = 0$ on $\Ga^*$. 
	
	(3) Since $\int_\Om r(\pt_{\theta} u)^2 \df z \leq \int_\Om (\pt_{\theta} u)^2 \df z < +\iy$,  by Theorem \ref{02.01.T1} and Young's inequality,
	\begin{equation*}
		\int_\Om \left|\pt_{\theta}\left[r(\pt_{\theta} u)^2\right]\right|\df z 
		= 2\int_\Om r |\pt_{\theta} u| |\pt_{\theta\theta} u| \df z 
		\leq \int_\Om (\pt_{\theta} u)^2 \df z + \int_\Om (\pt_{\theta\theta} u)^2 \df z < +\iy, 
	\end{equation*}
	and
	\begin{equation*}
		\begin{split}
			\int_\Om \left|\pt_r\left[r(\pt_{\theta} u)^2\right]\right|\df z 
			&\leq \int_\Om (\pt_{\theta} u)^2 \df z + 2\int_\Om r |\pt_{\theta} u| |\pt_{\theta r} u| \df z \\
			&\leq 2\int_\Om (\pt_{\theta} u)^2 \df z + \int_\Om r^\al (\pt_{\theta r} u)^2 \df z < +\iy,
		\end{split}
	\end{equation*}
	since $r^{2-\al} \leq 1$ for $\al \in [1,2)$. This implies that $r(\pt_{\theta} u)^2 \in W^{1,1}(\Om)$. 
	
	Similarly, $\int_\Om r^{1+\al}(\pt_r u)^2 \df z \leq \int_\Om r^\al (\pt_r u)^2 \df z < +\iy$. Using Theorem \ref{02.01.T1} again, we estimate
	\begin{equation*}
		\int_\Om \left|\pt_{\theta}\left[r^{1+\al}(\pt_r u)^2\right]\right|\df z 
		= 2\int_\Om r^{1+\al} |\pt_r u| |\pt_{\theta r} u| \df z 
		\leq \int_\Om r^\al (\pt_r u)^2 \df z + \int_\Om r^\al (\pt_{\theta r} u)^2 \df z < +\iy, 
	\end{equation*}  
	and
	\begin{equation*}
		\begin{split}
			\int_\Om \left|\pt_r\left[r^{1+\al}(\pt_r u)^2\right]\right|\df z 
			&\leq (1+\al)\int_\Om r^\al (\pt_r u)^2 \df z + 2\int_\Om r^{1+\al} |\pt_r u| |\pt_{rr} u| \df z \\
			&\leq (2+\al)\int_\Om r^\al (\pt_r u)^2 \df z + \int_\Om r^{2+\al}(\pt_{rr} u)^2 \df z < +\iy. 
		\end{split}
	\end{equation*}
	Hence, $r^{1+\al}(\pt_r u)^2 \in W^{1,1}(\Om)$. Summing these inclusions gives $r(\nabla u \cdot A\nabla u) = \sum_{i=1}^N r(\pt_{\theta} u)^2 + r^{1+\al}(\pt_r u)^2 \in W^{1,1}(\Om)$. 
	
	(4) Since $\pt_{\theta} u \in L^2(\Om)$, and Theorem \ref{02.01.T1} ensures that $\pt_{\theta\theta} u \in L^2(\Om)$  and $r^{\f{\al}{2}}\pt_r(\pt_{\theta_i} u) \in L^2(\Om)$. Since $u = 0$ on $\Ga = \mbT \ts \{1\}$ in the trace sense, we also have $\pt_{\theta} u = 0$ on $\Ga$, so $\pt_{\theta} u \in H_\Ga^1(\Om;w)$. Applying the result of part (1) to $\pt_{\theta} u$ yields $r(\pt_{\theta} u)^2 = 0$ on $\Ga^*$. 
	
	Finally, we show that $r^{1+\al}(\pt_r u)^2 = 0$ on $\Ga^*$. Observe that $\int_\Om (r\pt_r u)^2 \df z \leq \int_\Om r^\al (\pt_r u)^2 \df z < +\iy$,
	\begin{equation*}
		\int_\Om \left(\pt_{\theta}[r\pt_r u]\right)^2 \df z = \int_\Om r^2 (\pt_{\theta r} u)^2 \df z \leq \int_\Om r^\al (\pt_{\theta r} u)^2 \df z < +\iy, 
	\end{equation*}
	and
	\begin{equation*}
		\int_\Om r^\al \left(\pt_r[r\pt_r u]\right)^2 \df z = \int_\Om r^\al \left(\pt_r u + r\pt_{rr} u\right)^2 \df z \leq 2\int_\Om r^\al (\pt_r u)^2 \df z + 2\int_\Om r^{2+\al}(\pt_{rr} u)^2 \df z < +\iy. 
	\end{equation*}
	Thus, $r\pt_r u \in H^1(\Om;w)$. Choose a smooth cutoff function $\zeta = \zeta(\R) \in C^\iy()$ with $0 \leq \zeta \leq 1$ such that 
	\begin{equation*}
		\zeta(r) = 1 \quad \mbox{for } r \in \left[0, \f{1}{2}\right], \qquad \zeta(r) = 0 \quad \mbox{for } r \in \left[\f{3}{4}, 1\right].
	\end{equation*}
	Then $\zeta r\pt_r u \in H_\Ga^1(\Om;w) \s H_\Ga^1(\Om)$. Moreover, since $u \in D(\mcA)$, we have $A\nabla u \in H(\Div,\Om;w^{-1}) \s H(\Div,\Om)$, and on every $\Ga_\de^* = \mbT^N \ts \{\de\}$ with $\de \in (0, \f{1}{8})$, the normal trace of $A\nabla u$ is given by $\ga_{\nu,\de}(A\nabla u) = -r^\al \pt_r u|_{\Ga_\de^*}$ (as $A\nabla u$ belongs to $H^1$ on $\{\f{\de}{2} < r < 1\}$). Using $\zeta(\de) = 1$ for $\de \in (0, \f{1}{8})$, Lemma \ref{01.22.L5}, and Theorem \ref{01.22.T1}, we deduce that
	\begin{equation*}
		\begin{split} 
			-\int_{\Ga_\de^*} r^{1+\al}(\pt_r u)^2 \df S
			&= \lg \ga_{\nu,\de}(A\nabla u), (\zeta r\pt_r u)|_{\Ga_\de^*} \rg_{H^{-\f{1}{2}}(\Ga_\de^*), H^{\f{1}{2}}(\Ga_\de^*)} = g(\de; A\nabla u, \zeta r\pt_r u) \\
			&\ra g(0; A\nabla u, \zeta r\pt_r u) = \mcT_w(A\nabla u, \zeta r\pt_r u) = 0 
		\end{split} 
	\end{equation*}
	as $\de\ra0^+$. 
	On the other hand, since $r^{1+\al}(\pt_r u)^2 \in W^{1,1}(\Om)$, the trace map $\de \mapsto \int_{\Ga_\de^*} r^{1+\al}(\pt_r u)^2 \df S$ is continuous on $[0, \f{1}{8}]$ and converges to $\int_{\Ga^*} r^{1+\al}(\pt_r u)^2 \df S$ as $\de \ra 0^+$. Therefore, $\int_{\Ga^*} r^{1+\al}(\pt_r u)^2 \df S = 0$, which implies $r^{1+\al}(\pt_r u)^2 = 0$ on $\Ga^*$. Combining parts (3) and (4), we conclude that $r(\nabla u \cdot A\nabla u) \in W^{1,1}(\Om)$ and $r(\nabla u \cdot A\nabla u) = 0$ on $\Ga^*$. This completes the proof. 
\end{proof}

\subsection{Spectrum}\label{S2.5}

\begin{notation}\label{01.29.N1}
	From Lemma \ref{01.28.L2}, the partial differential operator $\mcA$ exists a discrete spectrum
	\begin{equation*}
		0<\la_1\leq \la_2\leq \la_3\leq \cdots\ra +\iy. 
	\end{equation*}
	i.e., $\la_n\ (n\in\N^*)$ satisfying the following equation
	\begin{equation}\label{01.29.1}
		\begin{cases}
			\mcA \Phi_n=\la_n\Phi_n, &\mbox{in }\Om,\\
			\Phi_n=0, &\mbox{on }\Ga, \\
			\f{\pt \Phi_n}{\pt\nu_A}=0, &\mbox{on } \Ga^*. 
		\end{cases}
	\end{equation}
	We call $\Phi_n$ the eigenfunction of $\mcA$ with respect to the eigenvalue $\la_n$. In what follows, we assume $\|\Phi_n\|_{L^2(\Om)}=1$ for all $n\in\N^*$, and it is obviously that $\{\Phi_n\}_{n\in\N}$ is a orthonormal basis of $L^2(\Om)$. (See \cite[Theorem 7 (pp. 728) in Appendix D]{Evans}, or the following lemma.) 
\end{notation}

\begin{lemma}\label{06.28.L1}
	Let $u = \sum_{i=1}^\iy u_i \Phi_i \in H_\Ga^1(\Om;w)$ with $u_i = (u,\Phi_i)_{L^2(\Om)}$ for all $i \in \N^*$. Then
	\begin{equation*}
		A^{\f{1}{2}}\nabla u = \sum_{i=1}^\iy u_i A^{\f{1}{2}}\nabla \Phi_i \mbox{ in } [L^2(\Om)]^2,  \mbox{ and }  \|u\|_{H_\Ga^1(\Om;w)} = \left(\sum_{i=1}^\iy \la_i u_i^2\right)^{\f{1}{2}}.
	\end{equation*}
	Moreover, 
	\begin{equation*}
		u \in H^2(\Om;w) \Lra \sum_{i=1}^\iy \la_i^2 u_i^2 < \iy,
	\end{equation*}
	and in this case,
	\begin{equation*}
		\mcA u = \sum_{i=1}^\iy \la_i u_i \Phi_i  \mbox{ in } L^2(\Om),   \mbox{ and } \|\mcA u\|_{L^2(\Om)} = \left(\sum_{i=1}^\iy \la_i^2 u_i^2\right)^{\f{1}{2}}.
	\end{equation*}
\end{lemma}

\begin{proof}
	Testing \eqref{01.29.1} with $\Phi_l$ and applying Theorem \ref{01.22.T2}\,(ii), we obtain
	\begin{equation}\label{06.04.3}
		\begin{split} 
		(\Phi_k, \Phi_l)_{H_\Ga^1(\Om;w)} 
		&= \int_\Om \nabla \Phi_k \cdot A\nabla \Phi_l \df z = \int_\Om (\mcA\Phi_k)\Phi_l \df z\\
		& = \la_k \int_\Om \Phi_k \Phi_l \df z = \de_{kl}\la_k,  \mbox{ for all } k,l \in \N^*,
		\end{split} 
	\end{equation}
	where $\de_{kl}$ is the Kronecker delta, defined as $\de_{kl} = 1$ for $k = l$ and $\de_{kl} = 0$ for $k \neq l$.
	
	We first show that $\{\la_k^{-\f{1}{2}}\Phi_k\}_{k=1}^\iy$ forms an orthonormal basis of $H_\Ga^1(\Om;w)$. By \eqref{06.04.3}, $\{\la_k^{-\f{1}{2}}\Phi_k\}_{k=1}^\iy$ is clearly an orthonormal system in $H_\Ga^1(\Om;w)$. To prove its completeness, suppose that $u \in H_\Ga^1(\Om;w)$ satisfies
	\begin{equation*}
		(u, \la_k^{-\f{1}{2}}\Phi_k)_{H_\Ga^1(\Om;w)} = \la_k^{-\f{1}{2}} \int_\Om \nabla u \cdot A\nabla \Phi_k \df z = 0,   \mbox{ for all } k \in \N^*.
	\end{equation*}
	Since $\Phi_k \in D(\mcA) = H^2(\Om;w)$ and $u \in H_\Ga^1(\Om;w)$, Theorem \ref{01.22.T2}\,(ii) implies
	\begin{equation*}
		0 = \int_\Om \nabla u \cdot A\nabla \Phi_k \df z = \int_\Om u(\mcA\Phi_k) \df z = \la_k \int_\Om u\Phi_k \df z = \la_k u_k, \mbox{ for all } k \in \N^*.
	\end{equation*}
	Because $\la_k > 0$, we get $u_k = (u,\Phi_k)_{L^2(\Om)} = 0$ for all $k \in \N^*$. Since $\{\Phi_k\}_{k=1}^\iy$ is an orthonormal basis of $L^2(\Om)$, it follows that $u = 0$. Thus, $\{\la_k^{-\f{1}{2}}\Phi_k\}_{k=1}^\iy$ is an orthonormal basis of $H_\Ga^1(\Om;w)$.
	
	Now, for any $u \in H_\Ga^1(\Om;w)$, expanding $u$ in the orthonormal basis $\{\la_i^{-\f{1}{2}}\Phi_i\}_{i=1}^\iy$ yields
	\begin{equation*}
		u = \sum_{i=1}^\iy e_i \la_i^{-\f{1}{2}}\Phi_i  \mbox{ in } H_\Ga^1(\Om;w), \mbox{ and }   \|u\|_{H_\Ga^1(\Om;w)}^2 = \sum_{i=1}^\iy e_i^2,
	\end{equation*}
	where the Fourier coefficients $e_i$ are computed via Theorem \ref{01.22.T2}\,(ii) as
	\begin{equation*}
		e_i = \left(u, \la_i^{-\f{1}{2}}\Phi_i\right)_{H_\Ga^1(\Om;w)} = \la_i^{-\f{1}{2}} \int_\Om \nabla u \cdot A\nabla \Phi_i \df z = \la_i^{-\f{1}{2}} \int_\Om u(\mcA\Phi_i) \df z = \la_i^{\f{1}{2}} \int_\Om u\Phi_i \df z = \la_i^{\f{1}{2}} u_i.
	\end{equation*}
	Consequently, $A^{\f{1}{2}}\nabla u = \sum_{i=1}^\iy u_i A^{\f{1}{2}}\nabla \Phi_i$ in $[L^2(\Om)]^2$ and $\|u\|_{H_\Ga^1(\Om;w)} = \left(\sum_{i=1}^\iy \la_i u_i^2\right)^{\f{1}{2}}$.
	
	Next, suppose $u \in H^2(\Om;w)$. For each $n \in \N^*$, set $\vp_n = \sum_{i=1}^n u_i\Phi_i \in D(\mcA)$. Using Theorem \ref{01.22.T2}\,(ii) and the symmetry of $\mcA$, we compute
	\begin{equation*}
		\begin{split}
			(\mcA u, \mcA\vp_n)_{L^2(\Om)}
			&= \sum_{i=1}^n u_i\la_i \int_\Om (\mcA u)\Phi_i \df z 
			= \sum_{i=1}^n u_i\la_i \int_\Om \nabla u \cdot A\nabla \Phi_i \df z \\
			&= \sum_{i=1}^n u_i\la_i \int_\Om u(\mcA\Phi_i) \df z 
			= \sum_{i=1}^n u_i\la_i^2 \int_\Om u\Phi_i \df z 
			= \sum_{i=1}^n \la_i^2 u_i^2.
		\end{split}
	\end{equation*}
	Since $\|\mcA\vp_n\|_{L^2(\Om)}^2 = \sum_{i=1}^n \la_i^2 u_i^2$, the Cauchy-Schwarz inequality gives
	\begin{equation*}
		\sum_{i=1}^n \la_i^2 u_i^2 = (\mcA u, \mcA\vp_n)_{L^2(\Om)} \leq \|\mcA u\|_{L^2(\Om)} \|\mcA\vp_n\|_{L^2(\Om)} = \|\mcA u\|_{L^2(\Om)} \left(\sum_{i=1}^n \la_i^2 u_i^2\right)^{\f{1}{2}},
	\end{equation*}
	which implies $\sum_{i=1}^n \la_i^2 u_i^2 \leq \|\mcA u\|_{L^2(\Om)}^2$ for all $n \in \N^*$. Letting $n \ra \iy$ yields $\sum_{i=1}^\iy \la_i^2 u_i^2 \leq \|\mcA u\|_{L^2(\Om)}^2 < \iy$.
	
	Conversely, assume that $u \in H_\Ga^1(\Om;w)$ satisfies $\sum_{i=1}^\iy \la_i^2 u_i^2 < \iy$. Since $\{\Phi_i\}_{i=1}^\iy$ is an orthonormal basis of $L^2(\Om)$, the partial sums $S_n := \sum_{i=1}^n \la_i u_i \Phi_i$ form a Cauchy sequence in $L^2(\Om)$ (as $\|S_m - S_n\|_{L^2(\Om)}^2 = \sum_{i=n+1}^m \la_i^2 u_i^2 \ra 0$), so $S := \sum_{i=1}^\iy \la_i u_i \Phi_i$ converges in $L^2(\Om)$ with $\|S\|_{L^2(\Om)} = \left(\sum_{i=1}^\iy \la_i^2 u_i^2\right)^{\f{1}{2}}$. For any test function $\vp \in C_0^\iy(\Om) \s H_\Ga^1(\Om;w)$, using the convergence $u = \sum_{i=1}^\iy u_i \Phi_i$ in $H_\Ga^1(\Om;w)$ and Theorem \ref{01.22.T2}\,(ii), we compute the distributional action of $\mcA u$ as
	\begin{equation*}
		\begin{split}
			\lg \mcA u, \vp \rg_{\mcD'(\Om), C_0^\iy(\Om)}
			&= \int_\Om \nabla u \cdot A\nabla \vp \df z 
			= \sum_{i=1}^\iy u_i \int_\Om \nabla \Phi_i \cdot A\nabla \vp \df z \\
			&= \sum_{i=1}^\iy u_i \int_\Om (\mcA\Phi_i)\vp \df z 
			= \sum_{i=1}^\iy \la_i u_i \int_\Om \Phi_i \vp \df z 
			= \left(\sum_{i=1}^\iy \la_i u_i \Phi_i, \vp\right)_{L^2(\Om)}.
		\end{split}
	\end{equation*}
	By the fundamental lemma of the calculus of variations, $\mcA u = \sum_{i=1}^\iy \la_i u_i \Phi_i \in L^2(\Om)$. By definition of $H^2(\Om;w)$, this implies $u \in H^2(\Om;w)$ and $\|\mcA u\|_{L^2(\Om)} = \left(\sum_{i=1}^\iy \la_i^2 u_i^2\right)^{\f{1}{2}}$. This completes the proof.
\end{proof}

\subsection{Existence and regularity of weak solutions for the degenerate parabolic equation}\label{S2.6}

\begin{definition}\label{01.30.D2}
	A function
	\begin{equation*}
		y \in L^2(0,T; H_\Ga^1(\Om;w)), \mbox{ with }   \pt_t y \in L^2(0,T; H_\Ga^{-1}(\Om;w))
	\end{equation*}
	is called a weak solution to \eqref{01.08.1} corresponding to $(y^0, f)$ if:
	\begin{enumerate}
		\item[(i)] for every $v \in H_\Ga^1(\Om;w)$ and a.e. $t \in (0,T)$,
		\begin{equation*}
			\lg \pt_t y(t), v \rg_{H_\Ga^{-1}(\Om;w), H_\Ga^1(\Om;w)} + (y(t), v)_{H_\Ga^1(\Om;w)} = (f(t), v)_{L^2(\Om)};
		\end{equation*}
		
		\item[(ii)] $y(0) = y^0$ in $L^2(\Om)$. 
	\end{enumerate}
\end{definition}

Note that by the standard Lions-Magenes embedding theorem applied to the Gelfand triple $H_\Ga^1(\Om;w) \hra L^2(\Om) \hra H_\Ga^{-1}(\Om;w)$, any function $y \in L^2(0,T; H_\Ga^1(\Om;w))$ with $\pt_t y \in L^2(0,T; H_\Ga^{-1}(\Om;w))$ belongs to $C([0,T]; L^2(\Om))$ (after possible modification on a set of measure zero), so the initial condition $y(0) = y^0$ in $L^2(\Om)$ is well defined.

\begin{theorem}\label{01.30.T1}
	Let $\al \in [1,2)$, $y^0 \in L^2(\Om)$, and $f \in L^2(Q)$. Then there exists a unique weak solution 
	\begin{equation*}
		y \in L^2(0,T; H_\Ga^1(\Om;w)), \mbox{ with }   \pt_t y \in L^2(0,T; H_\Ga^{-1}(\Om;w))
	\end{equation*}
	to equation \eqref{01.08.1}, satisfying
	\begin{equation}\label{01.30.5}
		\begin{split} 
			&\esssup_{t\in [0,T]} \|y(t)\|_{L^2(\Om)} + \|y\|_{L^2(0,T; H_\Ga^1(\Om;w))} + \|\pt_t y\|_{L^2(0,T; H_\Ga^{-1}(\Om;w))} \\
			&\leq C\left(\|f\|_{L^2(Q)} + \|y^0\|_{L^2(\Om)}\right), 
		\end{split} 
	\end{equation}
	where the constant $C > 0$ depends only on $\al$ and $T$. 
	
	Moreover, if we further assume $y^0 \in H_\Ga^1(\Om;w)$, then for any $\de_0 \in (0, \f{1}{16})$, the weak solution satisfies
	\begin{equation*}
		y \in L^2(0,T; D(\mcA)),  \mbox{ with }  \pt_t y \in L^2(Q), 
	\end{equation*}
	and 
	\begin{equation}\label{01.30.6}
		\begin{split}
			&\esssup_{t\in [0,T]} \|y(t)\|_{H_\Ga^1(\Om;w)} + \|y\|_{L^2(0,T; H^2(\Om_{\de_0}))} + \|y\|_{L^2(0,T; D(\mcA))} + \|\pt_t y\|_{L^2(Q)} \\
			&\leq C\left(\|f\|_{L^2(Q)} + \|y^0\|_{H_\Ga^1(\Om;w)}\right), 
		\end{split}
	\end{equation}
	where the constant $C > 0$ depends only on $\al$ and $T$ and $\de_0$. 
\end{theorem}

We postpone the proof of Theorem \ref{01.30.T1} to Appendix \ref{S4}.

\begin{corollary}\label{01.31.C1}
	Let $\al \in [1,2)$, $\de_0 \in (0, \f{1}{16})$, $y^0 \in D(\mcA^2)$ (i.e., $y^0 \in D(\mcA)$ and $\mcA y^0 \in D(\mcA)$), and $f = 0$. Then the weak solution $y$ to \eqref{01.08.1} satisfies $\pt_t y \in C([0,T]; H_\Ga^1(\Om;w)) \cap L^2(0,T; D(\mcA))$ and
	\begin{equation*}
		\esssup_{t\in [0,T]} \|\pt_t y(t)\|_{H_\Ga^1(\Om;w)} + \|\pt_t y\|_{L^2(0,T; H^2(\Om_{\de_0}))} + \|\pt_t y\|_{L^2(0,T; D(\mcA))} \leq C\|\mcA y^0\|_{H_\Ga^1(\Om;w)}, 
	\end{equation*}
	where the constant $C > 0$ depends only on $\al$ and $\de_0$. 
\end{corollary}

\begin{proof}
	By the eigenfunction expansion of the semigroup generated by $-\mcA$, the unique weak solution to \eqref{01.08.1} with $f = 0$ is given by
	\begin{equation*}
		y(z,t) = \sum_{n=1}^\iy e^{-\la_n t}(y^0, \Phi_n)_{L^2(\Om)} \Phi_n(z).
	\end{equation*}
	Since $y^0 \in D(\mcA^2)$, we have $\mcA y^0 \in D(\mcA) \s H_\Ga^1(\Om;w)$, and Lemma \ref{06.28.L1} ensures that $\sum_{n=1}^\iy \la_n^3 (y^0, \Phi_n)_{L^2(\Om)}^2 = \|\mcA y^0\|_{H_\Ga^1(\Om;w)}^2 < +\iy$. Differentiating the series term-by-term with respect to $t$, we see that
	\begin{equation*}
		\zeta(z,t) := \pt_t y(z,t) = -\sum_{n=1}^\iy \la_n e^{-\la_n t}(y^0, \Phi_n)_{L^2(\Om)} \Phi_n(z)
	\end{equation*}
	converges in $C([0,T]; H_\Ga^1(\Om;w))$ and solves the homogeneous system
	\begin{equation*}
		\begin{cases}
			\pt_t \zeta + \mcA \zeta = 0, & \mbox{in } Q, \\
			\zeta = 0, & \mbox{on } \Ga \ts (0,T), \\
			\f{\pt \zeta}{\pt \nu_A} = 0, & \mbox{on } \Ga^* \ts (0,T), \\
			\zeta(0) = -\mcA y^0, & \mbox{in } \Om. 
		\end{cases}
	\end{equation*}
	Applying Theorem \ref{01.30.T1} (specifically estimate \eqref{01.30.6}) to $\zeta = \pt_t y$ with initial datum $-\mcA y^0 \in H_\Ga^1(\Om;w)$ immediately yields the desired estimate. This completes the proof. 
\end{proof}

\begin{corollary}\label{02.02.C1}
	Let $\al \in [1,2)$, $y^0 \in H_\Ga^1(\Om;w)$, and $f \in L^2(Q)$. Let $y$ be the unique weak solution to \eqref{01.08.1}. Then 
	\begin{equation*}
		\pt_{\theta\theta} y \in L^2(Q), \quad r^{\f{\al}{2}}\pt_{\theta r} y \in L^2(Q),  \mbox{ and }   r^{1+\f{\al}{2}}\pt_{rr} y \in L^2(Q),
	\end{equation*}
	and 
	\begin{equation*}
		r y^2 = r y = 0  \mbox{ on } \Ga^* \ts (0,T), \quad r(\nabla y \cdot A\nabla y) = 0 \mbox{ on } \Ga^* \ts (0,T). 
	\end{equation*}
\end{corollary}

\begin{proof}
	By Theorem \ref{01.30.T1}, we have $y \in L^2(0,T; D(\mcA))$ and $\pt_t y \in L^2(Q)$. Consequently, for a.e. $t \in (0,T)$, $y(\cdot, t) \in D(\mcA)$ solves the degenerate elliptic problem \eqref{01.30.1} with right-hand side $g(\cdot, t) := f(\cdot, t) - \pt_t y(\cdot, t) \in L^2(\Om)$. Applying Theorem \ref{02.01.T1} (and its quantitative $L^2(\Om)$-estimates bounded by $C\|g(\cdot, t)\|_{L^2(\Om)}^2$) for a.e. $t \in (0,T)$ and integrating over $t \in (0,T)$ immediately yields the desired regularity in $L^2(Q)$. Furthermore, applying Lemma \ref{02.02.L1} to $y(\cdot, t)$ for a.e. $t \in (0,T)$, we obtain $r y^2 = r y = 0$ and $r(\nabla y \cdot A\nabla y) = 0$ on $\Ga^* \ts (0,T)$. This completes the proof. 
\end{proof}

\section{Carleman estimate and observability}\label{S3}

In this section, we consider the following backward degenerate parabolic equation:
\begin{equation}\label{02.02.2}
	\begin{cases}
		\pt_t \vp - \mcA \vp = 0, & \mbox{in } Q, \\
		\vp = 0, & \mbox{on } \Ga \ts (0,T), \\
		\f{\pt \vp}{\pt \nu_A} = 0, & \mbox{on } \Ga^* \ts (0,T), \\
		\vp(T) = \vp^T, & \mbox{in } \Om, 
	\end{cases}
\end{equation}
where $\vp^T \in D(\mcA^2)$. To derive the global Carleman estimate for \eqref{02.02.2}, we employ a cut-off technique combined with weighted energy multipliers.

Because of the cylindrical geometry of $\Om = \mbT \ts (0,1)$, the boundary regularity and trace properties established in Section \ref{S2} (see, in particular, Corollary \ref{02.02.C1}) allow us to rigorously justify all integration-by-parts  (using Theorem \ref{01.22.T2}) computations below. Note that for general degenerate parabolic equations on arbitrary domains, such boundary trace regularity and integration-by-parts identities are typically unavailable without domain approximation. We therefore clarify below why these integration-by-parts steps are valid in our setting.

We now introduce the Carleman weight functions. Set
\begin{equation*}
	\eta(z) = r^{2-\al}  \mbox{ for } z = (\theta,r) \in \Om,
\end{equation*}
and define
\begin{equation*}
	\Theta(t) = \f{1}{[t(T-t)]^4}, \qquad \xi(z,t) = \Theta(t)\big(\ga - \eta(z)\big),  \mbox{ for } (z,t) \in Q, 
\end{equation*}
where $\ga = \|\eta\|_{L^\iy(\Om)} + 1 = 2$. A direct computation gives
\begin{equation}\label{02.02.8}
	\nabla\eta = (2-\al)r^{1-\al}e_2, \quad \nabla\xi = -\Theta\nabla\eta = -(2-\al)\Theta r^{1-\al}e_2,
\end{equation}
and 
\begin{equation}\label{02.02.9}
	\pt_t\xi = \Theta'(\ga-\eta), \quad \pt_{tt}\xi = \Theta''(\ga-\eta), \quad \nabla\pt_t\xi = -(2-\al)\Theta' r^{1-\al}e_2. 
\end{equation}

Let $\om \Subset \Om$ be any non-empty open observation subdomain. We fix $\de_0 \in (0, \f{1}{8})$ sufficiently small such that $\dist(\om, \pt\Om) > 2\de_0$, and choose a smooth cut-off function $\zeta = \zeta(r) \in C^\iy(\R)$ satisfying $0 \leq \zeta \leq 1$,
\begin{equation*}
	\zeta(r) = 1  \mbox{ on } (-\iy, 2\de_0], \quad \zeta(r) = 0  \mbox{ on } [1-2\de_0, +\iy),
\end{equation*}
and $|\zeta'(r)| + |\zeta''(r)| \leq C$ for all $r \in \R$, where the constant $C > 0$ depends only on $\de_0$.

Setting 
\begin{equation*}
	\Phi = \zeta \vp, 
\end{equation*}
and noting that $\zeta = \zeta(r)$ depends only on $r$ with $\zeta \equiv 1$ near $\Ga^*$ and $\zeta \equiv 0$ near $\Ga$, we see that $\Phi$ satisfies the backward system
\begin{equation}\label{02.02.3}
	\begin{cases}
		\pt_t \Phi - \mcA \Phi = h, & \mbox{in } Q, \\
		\Phi = 0, & \mbox{on } \Ga \ts (0,T), \\
		\f{\pt \Phi}{\pt \nu_A} = 0, & \mbox{on } \Ga^* \ts (0,T), \\
		\Phi(T) = \zeta \vp^T, & \mbox{in } \Om, 
	\end{cases}
\end{equation}
where 
\begin{equation*}
	h = \vp\,\pt_r(r^\al \pt_r \zeta) + 2r^\al (\pt_r \zeta)(\pt_r \vp).
\end{equation*}
Observe that $\operatorname{supp} h \s \mbT \ts [2\de_0, 1-2\de_0] \ts (0,T)$ and $h \in L^2(Q)$, while $\zeta\vp^T \in D(\mcA^2) \s H_\Ga^1(\Om;w)$.

For any $s > 0$, define the transformed variable
\begin{equation*}
	\psi = \Phi e^{-s\xi} \iff \Phi = \psi e^{s\xi}. 
\end{equation*}
Since $\ga - \eta \geq 1$ on $\Om$ and $\Theta(t) \ra +\iy$ as $t \ra 0^+$ or $t \ra T^-$, the exponential weight $e^{-s\xi}$ decays rapidly at both temporal endpoints, so that
\begin{equation}\label{02.02.4}
	\psi(t) = 0   \mbox{ and }   \nabla\psi(t) \cdot A\nabla\psi(t) = 0 \mbox{ at } t = 0, T. 
\end{equation}
Moreover, from \eqref{02.02.3} and Corollary \ref{02.02.C1} (noting that $\zeta \equiv 1$ near $\Ga^*$ and $\zeta \equiv 0$ near $\Ga$), we have
\begin{equation}\label{02.02.5}
	\psi = \pt_t\psi = 0 \mbox{ on } \Ga \ts (0,T), \quad r\psi^2 = r\psi = 0   \mbox{ and }  r(\nabla\psi \cdot A\nabla\psi) = 0  \mbox{ on } \Ga^* \ts (0,T).
\end{equation}
In addition, using $\f{\pt u}{\pt\nu_A} = -r^\al \pt_r u$ on $\Ga^*$ and \eqref{02.02.8}, we compute on $\Ga^* \ts (0,T)$ that
\begin{equation*}
	\f{\pt\psi}{\pt\nu_A} = e^{-s\xi}\f{\pt\Phi}{\pt\nu_A} - (2-\al)s\Theta r e^{-s\xi}\Phi = 0,
\end{equation*} 
since $\f{\pt\Phi}{\pt\nu_A} = 0$ and $r\Phi = 0$ on $\Ga^* \ts (0,T)$.

Finally, substituting $\Phi = \psi e^{s\xi}$ into \eqref{02.02.3} yields the equivalent identity
\begin{equation}\label{02.02.6}
	e^{-s\xi} h = P_1\psi + P_2\psi \mbox{ in } Q, 
\end{equation}
where $P_1\psi = \sum_{i=1}^3 P_{1i}\psi$ and $P_2\psi = \sum_{j=1}^3 P_{2j}\psi$ are defined by
\begin{equation}\label{02.02.7}
	\begin{split}
		P_1\psi &= \pt_t\psi + 2s\nabla\psi \cdot A\nabla\xi + s\psi\Div(A\nabla\xi), \\
		P_2\psi &= \Div(A\nabla\psi) + s\psi\pt_t\xi + s^2\psi \nabla\xi \cdot A\nabla\xi. 
	\end{split}
\end{equation}

First, since $\vp^T \in D(\mcA^2)$, applying Theorem \ref{01.30.T1} and Corollary \ref{01.31.C1} (to the backward system \eqref{02.02.2} via time reversal $t \mapsto T - t$) shows that the solution $\vp$ satisfies
\begin{equation}\label{02.02.10}
	\pt_t\vp \in C([0,T]; H_\Ga^1(\Om;w)). 
\end{equation}
Second, combining Theorem \ref{01.30.T1}, Corollary \ref{02.02.C1}, and the proof of Lemma \ref{02.02.L1}, we also have
\begin{equation}\label{02.02.11}
	r\pt_r\vp \in L^2(0,T; H^1(\Om;w))
\end{equation}
and
\begin{equation}\label{02.02.12}
	r\vp^2, \, r(\nabla\vp \cdot A\nabla\vp) \in L^1(0,T; W^{1,1}(\Om)),
\end{equation}
with $r\vp^2 = r\vp = 0$ and $r(\nabla\vp \cdot A\nabla\vp) = 0$ on $\Ga^* \ts (0,T)$. Together with \eqref{02.02.4}-\eqref{02.02.5} and the smooth cut-off $\zeta$ (which vanishes near $\Ga$), these regularity and trace properties rigorously justify all integration-by-parts computations in the cross-product term $(P_1\psi, P_2\psi)_{L^2(Q)}$ below.

\subsection{Computation}\label{S3.1}

In this subsection, we shall compute $(P_1\psi, P_2\psi)_{L^2(Q)}$. For this, we denote 
$(\theta,r)=(z_1, z_2)$. 

(1) We compute $(P_{11}\psi, P_2\psi)_{L^2(Q)}$. 

Indeed, from Theorem \ref{01.22.T2} (ii) and \eqref{02.02.10} and \eqref{02.02.11} (i.e., $2s\nabla\psi\cdot A\nabla\xi=-2(2-\al)s\Theta r\pt_r\psi$),  and  \eqref{02.02.4} and \eqref{02.02.5}, and \eqref{02.02.8} and \eqref{02.02.9}, we have
\begin{equation*}
	\begin{split}
		(P_{11}\psi, P_2\psi)_{L^2(Q)}
		&=-\f{s}{2}\iint_Q \psi^2\xi_{tt}\df z\df t-s^2\iint_Q \psi^2\nabla\xi_t\cdot A \nabla\xi\df z\df t\\
		&=-\f{s}{2}\iint_Q \Theta''\psi^2(\ga-\eta)\df z\df t-(2-\al)^2s^2\iint_Q \Theta\Theta' \psi^2r^{2-\al}\df z\df t.
	\end{split}
\end{equation*}

(2) We compute $(P_{12}\psi+P_{13}\psi, P_{21}\psi)_{L^2(Q)}$. 

Indeed, from  \eqref{02.02.5} and  \eqref{02.02.11} and \eqref{02.02.12}, we have
\begin{equation*}
	\begin{split}
		&(P_{12}\psi+P_{13}\psi, P_{21}\psi)_{L^2(Q)}\\
		&=2s\iint_{\Sigma}(A\nabla\psi\cdot\nu)(\nabla\psi\cdot A\nabla\xi)\df S\df t-s\iint_{\Sigma}(A\nabla\psi\cdot\nabla\psi)(A\nabla\xi\cdot\nu)\df S\df t\\
		&\hspace{4.5mm}-2s\sum_{i,j=1}^2\iint_Q A_i\f{\pt\psi}{\pt z_i}\f{\pt A_j}{\pt z_i}\f{\pt\psi}{\pt z_j}\f{\pt \xi}{\pt z_j}\df z\df t-2s\iint_Q A\nabla\psi \cdot \left[D^2\xi(A\nabla\psi)\right]\df z\df t\\
		&\hspace{4.5mm}+s\sum_{i,j=1}^2\iint_Q \left(\f{\pt\psi}{\pt z_i}\right)^2\f{\pt A_i}{\pt z_j}A_j\f{\pt \xi}{\pt z_j}\df z\df t-s\iint_Q\psi A\nabla \psi\cdot \nabla\Div(A\nabla\xi)\df z\df t. 
	\end{split}
\end{equation*}
Hence, from \eqref{02.02.8} and $\nabla\Div(A\nabla\xi)=0$, we get 
\begin{equation*}
	\begin{split}
		&(P_{12}\psi+P_{13}\psi, P_{21}\psi)_{L^2(Q)}\\
		&=-2s\iint_{\Sigma}\Theta (A\nabla\psi\cdot\nu)(\nabla\psi\cdot A\nabla\eta)\df S\df t+s\iint_{\Sigma}\Theta (A\nabla\psi\cdot\nabla\psi)(A\nabla\eta\cdot\nu)\df S\df t\\
		&\hspace{4.5mm}+(2-\al)^2s\iint_Q \Theta r^\al (\pt_r\psi)^2\df z\df t. 
	\end{split}
\end{equation*}

(3) We compute $(P_{12}\psi+ P_{13}\psi,P_{22}\psi)_{L^2(Q)}$. 

Indeed, from \eqref{02.02.5} and \eqref{02.02.12} and Lemma \ref{02.02.L1} (i.e., $r\psi^2=0$ on $\Ga^*$), we have
\begin{equation*}
	\begin{split}
		(P_{12}\psi+P_{13}\psi, P_{22}\psi)_{L^2(Q)}
		&=-s^2\iint_Q \psi^2\nabla\xi_t\cdot A\nabla\xi\df z\df t\\
		&=-(2-\al)^2s^2\iint_Q \Theta \Theta' \psi^2r^{2-\al}\df z\df t. 
	\end{split}
\end{equation*}

(4) We compute $(P_{12}\psi+P_{13}\psi, P_{23}\psi)_{L^2(Q)}$. 

Indeed, from \eqref{02.02.5} and  \eqref{02.02.12} and Lemma \ref{02.02.L1} (i.e., $r\psi^2=0$ on $\Ga^*$), we have
\begin{equation*}
	\begin{split}
		(P_{12}\psi+P_{13}\psi,P_{23}\psi)_{L^2(Q)}
		&=-s^3\iint_Q \psi^2 \nabla\xi \cdot A\nabla (\nabla\xi\cdot A\nabla\xi)\df z\df t\\
		&=(2-\al)^4s^3\iint_Q \Theta^3\psi^2r^{2-\al}\df z\df t.
	\end{split}
\end{equation*}

\subsection{Estimate}\label{S3.2}

{(1) Vanishing of the boundary integrals on $\Sigma = (\Ga^* \cup \Ga) \ts (0,T)$.} 

On the degenerate lateral boundary $\Ga^* \ts (0,T)$, the outward unit normal vector is $\nu = (0,-1)$ and $A\nabla\eta = (2-\al)r e_2$, so that $A\nabla\eta \cdot \nu = -(2-\al)r$. By the homogeneous conormal boundary condition $\f{\pt\psi}{\pt\nu_A} = A\nabla\psi \cdot \nu = 0$ on $\Ga^* \ts (0,T)$ in \eqref{02.02.5}, together with Corollary \ref{02.02.C1} (which implies $r(\nabla\psi \cdot A\nabla\psi) = 0$ on $\Ga^* \ts (0,T)$), we obtain
\begin{equation*}
	\begin{split}
		&-2s\iint_{\Ga^* \ts (0,T)} \Theta (A\nabla\psi \cdot \nu)(\nabla\psi \cdot A\nabla\eta)\df S\df t + s\iint_{\Ga^* \ts (0,T)} \Theta (A\nabla\psi \cdot \nabla\psi)(A\nabla\eta \cdot \nu)\df S\df t \\
		&= -2s\iint_{\Ga^* \ts (0,T)} \Theta \f{\pt\psi}{\pt\nu_A}(\nabla\psi \cdot A\nabla\eta)\df S\df t - (2-\al)s\iint_{\Ga^* \ts (0,T)} \Theta r(\nabla\psi \cdot A\nabla\psi)\df S\df t = 0.
	\end{split}
\end{equation*}
On the other hand, since $\zeta(r) = 0$ on $[1-2\de_0, +\iy)$, we have $\psi = \zeta\vp e^{-s\xi} \equiv 0$ on $\Om_{1-2\de_0} \ts (0,T)$. Consequently, $\psi$ and $\nabla\psi$ vanish identically near $\Ga \ts (0,T)$, and hence
\begin{equation*}
	-2s\iint_{\Ga \ts (0,T)} \Theta (A\nabla\psi \cdot \nu)(\nabla\psi \cdot A\nabla\eta)\df S\df t + s\iint_{\Ga \ts (0,T)} \Theta (A\nabla\psi \cdot \nabla\psi)(A\nabla\eta \cdot \nu)\df S\df t = 0.
\end{equation*}

(2) Absorption of lower-order terms in $(P_1\psi, P_2\psi)_{L^2(Q)}$.

Recall that $\Theta(t) = [t(T-t)]^{-4}$ satisfies $\Theta(t) \geq \Theta_0 := (\f{T}{2})^{-8} > 0$,
\begin{equation*} 
	|\Theta'| \leq C\Theta^{\f{5}{4}}, \quad |\Theta\Theta'| \leq C\Theta^{\f{9}{4}} \leq C\Theta^3,  \mbox{ and }   |\Theta''| \leq C\Theta^{\f{3}{2}}, 
\end{equation*}
where $C > 0$ denotes generic constants depending only on $T$. Consequently,
\begin{equation*}
	-2(2-\al)^2 s^2 \iint_Q \Theta\Theta' r^{2-\al} \psi^2 \df z\df t \geq -C s^2 \iint_Q \Theta^3 r^{2-\al} \psi^2 \df z\df t,
\end{equation*}
where $C > 0$ depends only on $\al$ and $T$. 

To estimate the term involving $\Theta''$, note that $0 \leq \ga - \eta \leq 2$ on $\Om$, so
\begin{equation*}
	-\f{s}{2}\iint_Q \Theta''(\ga-\eta)\psi^2 \df z\df t \geq -C s \iint_Q \Theta^{\f{3}{2}} \psi^2 \df z\df t.
\end{equation*}
We distinguish two cases for $\al \in [1,2)$:
\begin{itemize}
	\item If $\al \in (1,2)$, applying Young's inequality and Lemma \ref{01.28.L1}\,(1) yields
	\begin{equation*}
		\begin{split}
			-C s \iint_Q \Theta^{\f{3}{2}} \psi^2 \df z\df t
			&\geq -C s^2 \iint_Q \Theta^2 r^{2-\al} \psi^2 \df z\df t - C \iint_Q \Theta r^{\al-2} \psi^2 \df z\df t \\
			&\geq -C s^2 \iint_Q \Theta^3 r^{2-\al} \psi^2 \df z\df t - C \iint_Q \Theta r^\al (\pt_r\psi)^2 \df z\df t.
		\end{split}
	\end{equation*}
	
	\item If $\al = 1$, writing $s\Theta^{\f{3}{2}}\psi^2 = \left(s^{\f{3}{4}}\Theta r^{\f{1}{2}}\psi\right)\left(s^{\f{1}{4}}\Theta^{\f{1}{2}}r^{-\f{1}{2}}\psi\right)$ and applying Young's inequality together with Lemma \ref{01.28.L1}\,(2) (with $\be = \f{1}{2}$ and $\la = 1$), we obtain
	\begin{equation*}
		\begin{split}
			-C s \iint_Q \Theta^{\f{3}{2}} \psi^2 \df z\df t
			&\geq -C s^{\f{3}{2}} \iint_Q \Theta^2 r \psi^2 \df z\df t - C s^{\f{1}{2}} \iint_Q \Theta r^{-\f{1}{2}} \psi^2 \df z\df t \\
			&\geq -C s^2 \iint_Q \Theta^3 r \psi^2 \df z\df t - C s^{\f{1}{2}} \iint_Q \Theta r (\pt_r\psi)^2 \df z\df t.
		\end{split}
	\end{equation*}
\end{itemize}
Combining both cases, for all $\al \in [1,2)$ and all $s \geq 1$, we have
\begin{equation*}
	-\f{s}{2}\iint_Q \Theta''(\ga-\eta)\psi^2 \df z\df t \geq -C s^2 \iint_Q \Theta^3 r^{2-\al} \psi^2 \df z\df t - C s^{\f{1}{2}} \iint_Q \Theta r^\al (\pt_r\psi)^2 \df z\df t,
\end{equation*}
where the constant $C > 0$ depends only on $\al$ and $T$.

(3)   From (1) and (2), choosing $s_0\geq1$, depending only $\al$ and $T$, then for every $s\geq s_0$, we have
\begin{equation*}
	\begin{split}
		&s\iint_Q\Theta r^\al (\pt_r\psi)^2\df z\df t+s^3\iint_Q \Theta^3\psi^2r^{2-\al}\df z\df t \\
		&\leq C\iint_Q h^2e^{-2s\xi}\df z\df t \leq  C\iint_{\mbT \ts (2\de_0,1-2\de_0)\ts (0,T)}\left(\vp^2r^{2-\al}+r^\al (\pt_r\vp)^2\right) e^{-2s\xi}\df z\df t, 
	\end{split}
\end{equation*}
where the constant $C>0$ depending only on $\al, T$ and $\de_0$. Note that  $\psi=\zeta\vp e^{-s\xi}$, then 
\begin{equation*}
	\pt_r\psi=e^{-s\xi}\left[\zeta \pt_r\vp+\vp \pt_r\zeta+(2-\al)s\zeta \vp\Theta r^{1-\al}\right], 
\end{equation*}
and hence
\begin{equation}\label{02.03.1}
	\begin{split}
		&\iint_Q \zeta^2\Theta r^\al (\pt_r\vp)^2e^{-2s_0\xi}\df z\df t+\iint_Q \zeta^2\Theta^3\vp^2r^{2-\al}e^{-2s_0\xi}\df z\df t\\
		&\leq C\iint_{\mbT \ts (2\de_0,1-2\de_0)\ts (0,T)}\left(\vp^2r^{2-\al}+r^\al (\pt_r\vp)^2\right) e^{-2s_0\xi}\df z\df t,
	\end{split}
\end{equation}
where the constant $C>0$ and $s_0\geq 1$ depend only on $\al$ and $T$ and $\de_0$.

(4) Choosing $\Xi=\Xi(r)\in C^\iy(\ol\R), 0\leq \Xi\leq 1$ such that 
\begin{equation*}
	\Xi=1 \mbox{ on } (2\de_0,1-2\de_0), \quad \Xi=0 \mbox{ on }\R-(\de_0,1-\de_0),\quad |\Xi'|\leq C\mbox{ and }|\Xi''|\leq C, 
\end{equation*}
where the constants $C>0$ depend only on $\de_0$. Multiplying \eqref{02.02.2} by $v=\Xi^2\vp e^{-2s_0\xi}$, integrating on $Q$, we get $v(0)=v(T)=0$, and 
\begin{equation*}
	\begin{split}
		\iint_{\mbT \ts (2\de_0,1-2\de_0)\ts (0,T)} (\nabla\vp\cdot A\nabla\vp) e^{-2s_0\xi}\df z\df t
		&\leq \iint_Q \Xi^2(\nabla \vp\cdot A\nabla\vp) e^{-2s_0\xi}\df z\df t\\
		&\leq C\iint_{\mbT \ts (\de_0,1-\de_0)\ts (0,T)} \Theta^3\vp^2r^{2-\al} e^{-2s_0\xi}\df z\df t.
	\end{split}
\end{equation*} 
This, together with \eqref{02.03.1}, we get
\begin{equation}\label{02.03.2}
	\begin{split}
		&\iint_Q \zeta^2\Theta r^\al (\pt_r\vp)^2e^{-2s_0\xi}\df z\df t+\iint_Q \zeta^2\Theta^3\vp^2r^{2-\al}e^{-2s_0\xi}\df z\df t\\
		&\leq C\iint_{\mbT \ts (\de_0,1-\de_0)\ts (0,T)} \Theta^3\vp^2r^{2-\al} e^{-2s_0\xi}\df z\df t,
	\end{split}
\end{equation}
where the positive constant $C$ depends only on $\al$ and $\de_0$.

(5) 
Notice that for each $t \in (0,T)$, the function $u(\cdot,t) := \zeta\vp(\cdot,t) e^{-s_0\xi(\cdot,t)}$ belongs to $H_\Ga^1(\Om;w)$ (since $\zeta \equiv 0$ near $\Ga$). Moreover, computing its radial derivative yields
\begin{equation*}
	r^\al (\pt_r u)^2 \leq 3\zeta^2 r^\al (\pt_r\vp)^2 e^{-2s_0\xi} + 3(\pt_r\zeta)^2 r^\al \vp^2 e^{-2s_0\xi} + 3(2-\al)^2 s_0^2 \Theta^2 \zeta^2 r^{2-\al}\vp^2 e^{-2s_0\xi}.
\end{equation*}
We estimate $\iint_Q \zeta^2\Theta\vp^2 e^{-2s_0\xi}\df z\df t$ by considering two cases:
\begin{itemize}
	\item If $\al \in (1,2)$, using the elementary inequality $1 \leq r^{2-\al} + r^{\al-2}$ for $r \in (0,1)$, Lemma \ref{01.28.L1}\,(1), and $\operatorname{supp}(\pt_r\zeta) \s [2\de_0, 1-2\de_0]$, we obtain
	\begin{equation*}
		\begin{split}
			\iint_Q \zeta^2\Theta\vp^2 e^{-2s_0\xi}\df z\df t
			&\leq \iint_Q \zeta^2\Theta\vp^2 r^{2-\al} e^{-2s_0\xi}\df z\df t + \iint_Q \zeta^2\Theta\vp^2 r^{\al-2} e^{-2s_0\xi}\df z\df t \\
			&\leq C\iint_Q \zeta^2\Theta^3\vp^2 r^{2-\al} e^{-2s_0\xi}\df z\df t + C\iint_Q \zeta^2\Theta r^\al (\pt_r\vp)^2 e^{-2s_0\xi}\df z\df t \\
			&\hspace{4.5mm} + C\iint_{\mbT \ts (\de_0, 1-\de_0) \ts (0,T)} \Theta^3\vp^2 r^{2-\al} e^{-2s_0\xi}\df z\df t.
		\end{split}
	\end{equation*}
	
	\item If $\al = 1$, using $1 \leq r + r^{-\f{1}{2}}$ for $r \in (0,1)$ and Lemma \ref{01.28.L1}\,(2) (with $\be = \f{1}{2}$ and $\la = 1$), we similarly obtain
	\begin{equation*}
		\begin{split}
			\iint_Q \zeta^2\Theta\vp^2 e^{-2s_0\xi}\df z\df t
			&\leq \iint_Q \zeta^2\Theta\vp^2 r e^{-2s_0\xi}\df z\df t + \iint_Q \zeta^2\Theta\vp^2 r^{-\f{1}{2}} e^{-2s_0\xi}\df z\df t \\
			&\leq C\iint_Q \zeta^2\Theta^3\vp^2 r e^{-2s_0\xi}\df z\df t + C\iint_Q \zeta^2\Theta r (\pt_r\vp)^2 e^{-2s_0\xi}\df z\df t \\
			&\hspace{4.5mm} + C\iint_{\mbT \ts (\de_0, 1-\de_0) \ts (0,T)} \Theta^3\vp^2 r e^{-2s_0\xi}\df z\df t.
		\end{split}
	\end{equation*}
\end{itemize}
In both cases, applying \eqref{02.03.2} and noting that $\zeta \equiv 1$ on $(0, \de_0)$ yields
\begin{equation}\label{02.03.3}
	\iint_{\mbT \ts (0,\de_0) \ts (0,T)} \Theta\vp^2 e^{-2s_0\xi}\df z\df t \leq C\iint_{\mbT \ts (\de_0, 1-\de_0) \ts (0,T)} \Theta^3\vp^2 r^{2-\al} e^{-2s_0\xi}\df z\df t, 
\end{equation}
where the constant $C > 0$ depends only on $\al$, $T$, and $\de_0$.

(6) 
Set $\tilde{\eta}(z) = 1 - r$ and $\tilde{\xi}(z,t) = \Theta(t)\big(\ga - \tilde{\eta}(z)\big)$ with $\ga = 2$, and replace the cut-off function $\zeta$ by $\tilde{\zeta} = 1 - \zeta$. Note that $\operatorname{supp}\tilde{\zeta} \s [2\de_0, 1]$, so the equation is uniformly parabolic on $\operatorname{supp}\tilde{\zeta}$, and on $\Ga = \mbT \ts \{1\}$ (where $\nu = (0,1)$ and $\tilde{\psi} := \tilde{\zeta}\vp e^{-s\tilde{\xi}} = 0$) we have $\nabla\tilde{\psi} = (\pt_r\tilde{\psi})\nu$ and $\nabla\tilde{\xi} \cdot \nu = -\Theta\nabla\tilde{\eta} \cdot \nu = \Theta > 0$, which implies that the lateral boundary integral on $\Ga \ts (0,T)$ satisfies
\begin{equation*}
	\begin{split} 
	&2s\iint_{\Ga \ts (0,T)} (A\nabla\tilde{\psi} \cdot \nu)(\nabla\tilde{\psi} \cdot A\nabla\tilde{\xi})\df S\df t - s\iint_{\Ga \ts (0,T)} (A\nabla\tilde{\psi} \cdot \nabla\tilde{\psi})(A\nabla\tilde{\xi} \cdot \nu)\df S\df t\\
	& = s\iint_{\Ga \ts (0,T)} \Theta(\pt_r\tilde{\psi})^2\df S\df t \geq 0.
	\end{split} 
\end{equation*}
Dropping this non-negative boundary term and repeating the same arguments as in steps (1)--(5) with $(\tilde{\eta}, \tilde{\zeta}, \tilde{\xi})$, we obtain
\begin{equation}\label{02.03.4}
	\iint_{\mbT \ts (1-\de_0, 1) \ts (0,T)} \Theta\vp^2 e^{-2s_0\tilde{\xi}}\df z\df t \leq C\iint_{\mbT \ts (\de_0, 1-\de_0) \ts (0,T)} \Theta^3\vp^2 e^{-2s_0\tilde{\xi}}\df z\df t, 
\end{equation}
where the constant $C > 0$ depends only on $\al$, $T$, and $\de_0$.

(7) 
Combining \eqref{02.03.3} and \eqref{02.03.4}, and trivially bounding the intermediate strip $\mbT \ts [\de_0, 1-\de_0] \ts (0,T)$, we obtain
\begin{equation*}
	\begin{split}
		&\iint_{\mbT \ts (0, 1-\de_0) \ts (0,T)} \Theta\vp^2 e^{-2s_0\xi}\df z\df t + \iint_{\mbT \ts (1-\de_0, 1) \ts (0,T)} \Theta\vp^2 e^{-2s_0\tilde{\xi}}\df z\df t \\
		&\leq C\iint_{\mbT \ts (\de_0, 1-\de_0) \ts (0,T)} \left(\Theta^3 r^{2-\al} e^{-2s_0\xi} + \Theta^3 e^{-2s_0\tilde{\xi}}\right)\vp^2 \df z\df t, 
	\end{split}
\end{equation*}
where the constant $C > 0$ depends only on $\al$, $T$, and $\de_0$. Observe that there exist positive constants $c_0, C_0 > 0$, depending only on $\al$, $T$, and $\de_0$, such that
\begin{equation*}
	\min\left\{\Theta e^{-2s_0\xi}, \, \Theta e^{-2s_0\tilde{\xi}}\right\} \geq c_0  \mbox{ for all } (z,t) \in \Om \ts \left(\f{T}{4}, \f{3T}{4}\right),
\end{equation*}
and
\begin{equation*}
	\Theta^3 r^{2-\al} e^{-2s_0\xi} + \Theta^3 e^{-2s_0\tilde{\xi}} \leq C_0   \mbox{ for all } (z,t) \in Q.
\end{equation*}
Consequently, it follows that
\begin{equation*}
	\int_{\f{T}{4}}^{\f{3T}{4}} \int_\Om \vp^2 \df z\df t \leq C\iint_{\mbT \ts (\de_0, 1-\de_0) \ts (0,T)} \vp^2 \df z\df t, 
\end{equation*}
where $C > 0$ depends only on $\al$, $T$, and $\de_0$. Finally, testing \eqref{02.02.2} with $\vp$ yields $\f{1}{2}\f{\df}{\df t}\|\vp(t)\|_{L^2(\Om)}^2 = \|\vp(t)\|_{H_\Ga^1(\Om;w)}^2 \geq 0$ for all $t \in [0,T]$, so $\|\vp(0)\|_{L^2(\Om)} \leq \|\vp(t)\|_{L^2(\Om)}$ for all $t \in [0,T]$. Integrating over $t \in (\f{T}{4}, \f{3T}{4})$, we conclude that
\begin{equation}\label{02.03.5}
	\int_\Om \vp^2(0) \df z \leq \f{2}{T}\int_{\f{T}{4}}^{\f{3T}{4}} \int_\Om \vp^2 \df z\df t \leq C\iint_{\mbT \ts (\de_0, 1-\de_0) \ts (0,T)} \vp^2 \df z\df t, 
\end{equation}
where the constant $C > 0$ depends only on $\al$, $T$, and $\de_0$.

\subsection{Observability}\label{S3.3}

(8) Density extension to $\vp^T \in L^2(\Om)$.
 
Let $\vp^T \in L^2(\Om)$. Expanding $\vp^T$ in the orthonormal basis $\{\Phi_n\}_{n=1}^\iy$ of $L^2(\Om)$ gives
\begin{equation*}
	\vp^T = \sum_{n=1}^\iy (\vp^T, \Phi_n)_{L^2(\Om)}\Phi_n \mbox{ with} \quad \sum_{n=1}^\iy (\vp^T, \Phi_n)_{L^2(\Om)}^2 < +\iy.
\end{equation*}
For each $m \in \N^*$, define the truncated terminal datum
\begin{equation*}
	\vp_m^T = \sum_{n=1}^m (\vp^T, \Phi_n)_{L^2(\Om)}\Phi_n.
\end{equation*}
By Lemma \ref{06.28.L1}, we have $\vp_m^T \in D(\mcA^2)$ for every $m \in \N^*$, and $\vp_m^T \ra \vp^T$ strongly in $L^2(\Om)$ as $m \ra \iy$. Let $\vp_m$ and $\vp$ denote the unique weak solutions to the backward system \eqref{02.02.2} with terminal data $\vp_m^T$ and $\vp^T$, respectively. Applying the energy estimate \eqref{01.30.5} (via time reversal $t \mapsto T - t$) to $\vp_m - \vp$, we obtain
\begin{equation*}
	\vp_m(0) \ra \vp(0) \mbox{ strongly in } L^2(\Om),   \mbox{ and }   \vp_m \ra \vp  \mbox{ strongly in } L^2(Q)  \mbox{ as } m \ra \iy. 
\end{equation*}
Since \eqref{02.03.5} holds for each $\vp_m$, passing to the limit as $m \ra \iy$ shows that \eqref{02.03.5} remains valid for all $\vp^T \in L^2(\Om)$. 
Moreover, for each weak solution $\psi$ of \eqref{02.02.2} corresponding to $(\psi^T,0)$, from Step 6 in the proof of \eqref{01.30.5} and \eqref{01.30.6}, we have
\begin{equation*}
	\begin{split}
		\int_0^{\f{T}{2}}\int_\Ga \left(\f{\pt\psi}{\pt\nu_A}\right)^2\df S\,\df t
		&\leq C\|\psi\|_{L^2(0,\f{T}{2}; H^2(\Om_{\f{1}{2}}))}^2
		\leq C\left\|\psi\left(\f{T}{2}\right)\right\|_{H_\Ga^1(\Om;w)}^2\\
		&\leq C\|\psi\|_{L^2(0,T; H_\Ga^1(\Om;w))}^2
		\leq C\|\psi^T\|_{L^2(\Om)}^2,
	\end{split}
\end{equation*}
where the positive constants $C$ depend only on $\al$ and $T$. Since $\vp_m^T \ra \vp^T$ strongly in $L^2(\Om)$, it follows that
\begin{equation*}
	\f{\pt\vp_m}{\pt \nu_A}\ra \f{\pt\vp}{\pt \nu_A} \text{ strongly in } L^2\left(0,\f{T}{2}; L^2(\Ga)\right) \text{ as } m\ra\iy.
\end{equation*}

We summarize this observability result in the following theorem.

\begin{theorem}\label{02.03.T1}
	Let $\al \in [1,2)$ and $\vp^T \in L^2(\Om)$. Let $\om \Subset \Om$ be any non-empty open subset and set $\de_0 = \min\left\{\f{1}{2}\dist(\om, \pt\Om), \f{1}{16}\right\}$. Then the unique weak solution $\vp$ to the backward equation \eqref{02.02.2} satisfies the observability inequality
	\begin{equation}\label{02.03.6}
		\int_\Om \vp^2(0) \df z \leq C\iint_{\mbT \ts (\de_0, 1-\de_0) \ts (0,T)} \vp^2 \df z\df t, 
	\end{equation}
	where the constant $C > 0$ depends only on $\al$, $T$, and $\de_0$. 
\end{theorem}

Furthermore, if we take $\zeta \equiv 1$ on $\Om$ (so that no interior cut-off is applied), the non-vanishing boundary integral on the non-degenerate boundary $\Ga \ts (0,T)$ yields the following boundary observability inequality.

\begin{corollary}\label{02.03.C1}
	Let $\al \in [1,2)$ and $\vp^T \in L^2(\Om)$. Then there exists a positive constant $C$, depending only on $\al$ and $T$, such that the unique weak solution $\vp$ to \eqref{02.02.2} satisfies
	\begin{equation}\label{02.03.7}
		\int_\Om \vp^2(0) \df z \leq C\iint_{\Ga \ts (0,T)} \left(\f{\pt\vp}{\pt \nu_A}\right)^2 \df S\df t. 
	\end{equation}
\end{corollary}

\begin{proof}
	First assume $\vp^T \in D(\mcA^2)$. By the smoothing property of the backward equation, $\vp(\f{T}{2}) \in D(\mcA^2)$. We apply the preceding Carleman argument on the time interval $(0,\f{T}{2})$, with terminal datum $\vp(\f{T}{2})$ and with $T$ replaced by $\f{T}{2}$ in the weight functions, which we still denote by $\Theta$ and $\xi$. Take $\zeta \equiv 1$ in the definition $\psi = \vp e^{-s\xi}$, so that $h \equiv 0$ in \eqref{02.02.3}. Note that by Theorem \ref{01.30.T1}, $\vp \in L^2(0,\f{T}{2}; H^2(\Om_{\de_0}))$, and hence $\f{\pt\vp}{\pt\nu_A} \in L^2(\Ga \ts (0,\f{T}{2}))$ by the classical Sobolev trace theorem. On $\Ga = \mbT \ts \{1\}$, we have $\nu = (0,1)$, $A|_{\Ga} = I_2$, $\psi = 0$ (which implies $\nabla\psi = (\pt_r\psi)\nu$ and $\pt_r\psi = e^{-s\xi}\pt_r\vp = e^{-s\xi}\f{\pt\vp}{\pt\nu_A}$), and $A\nabla\eta \cdot \nu = (2-\al)$. Evaluating the lateral boundary integrals on $\Ga \ts (0,\f{T}{2})$ from step (2) of Subsection \ref{S3.1} gives
	\begin{equation*}
		\begin{split}
			&-2s\iint_{\Ga \ts (0,\f{T}{2})} \Theta(A\nabla\psi \cdot \nu)(\nabla\psi \cdot A\nabla\eta)\df S\df t + s\iint_{\Ga \ts (0,\f{T}{2})} \Theta(A\nabla\psi \cdot \nabla\psi)(A\nabla\eta \cdot \nu)\df S\df t \\
			&= -2(2-\al)s\iint_{\Ga \ts (0,\f{T}{2})} \Theta(\pt_r\psi)^2 \df S\df t + (2-\al)s\iint_{\Ga \ts (0,\f{T}{2})} \Theta(\pt_r\psi)^2 \df S\df t \\
			&= -(2-\al)s\iint_{\Ga \ts (0,\f{T}{2})} \Theta\left(\f{\pt\vp}{\pt\nu_A}\right)^2 e^{-2s\xi}\df S\df t,
		\end{split}
	\end{equation*}
	while the boundary integrals on $\Ga^* \ts (0,\f{T}{2})$ still vanish as in step (1) of Subsection \ref{S3.2}. Moving this negative boundary term to the right-hand side and repeating the absorption estimates in steps (2), (5), and (7) with $\zeta \equiv 1$ (and $h \equiv 0$), we obtain for a fixed $s_0 \geq 1$ (depending only on $\al$ and $T$),
	\begin{equation*}
		\int_\Om \vp^2(0)\df z \leq C\iint_{\Ga \ts (0,\f{T}{2})} \Theta\left(\f{\pt\vp}{\pt\nu_A}\right)^2 e^{-2s_0\xi}\df S\df t \leq C\iint_{\Ga \ts (0,\f{T}{2})} \left(\f{\pt\vp}{\pt\nu_A}\right)^2 \df S\df t,
	\end{equation*}
	since $\Theta e^{-2s_0\xi}$ is uniformly bounded on $\Ga \ts (0,\f{T}{2})$. 
	
	Finally, extending this estimate to general $\vp^T \in L^2(\Om)$ by the density argument in Step 8 yields \eqref{02.03.7}, namely,
	\begin{equation*}
		\int_\Om \vp^2(0)\df z
		\leq C\iint_{\Ga\ts (0,\f{T}{2})}\left(\f{\pt\vp}{\pt \nu_A}\right)^2\df S\,\df t
		\leq C\iint_{\Ga \ts (0,T)}\left(\f{\pt\vp}{\pt \nu_A}\right)^2\df S\,\df t,
	\end{equation*}
	where the positive constants $C$ depend only on $\al$ and $T$. 
	This completes the proof.
\end{proof}

Now, we present one of the main results of this paper, which establishes the observability inequality from an arbitrary space-time measurable subset $D \s Q$ of positive measure bounded away from the lateral boundary $\pt\Om \ts (0,T)$.

\begin{theorem}\label{02.03.T2}
	Let $\al \in [1,2)$ and $\vp^T \in L^2(\Om)$. Let $D \s Q$ be a measurable subset of positive measure ($|D| > 0$) satisfying $\dist(D, \pt\Om \ts (0,T)) > 0$, and set
	\begin{equation*}
		\de_0 = \min\left\{\f{1}{2}\dist(D, \pt\Om \ts (0,T)), \f{1}{16}\right\} > 0.
	\end{equation*}
	Then there exists a positive constant $C$, depending only on $\al$, $T$, $\de_0$, and $|D|$, such that the unique weak solution $\vp$ to \eqref{02.02.2} satisfies
	\begin{equation}\label{02.03.8}
		\int_\Om \vp^2(0) \df z \leq C\iint_{D} \vp^2 \df z\df t. 
	\end{equation}
\end{theorem}

\begin{proof}
	Since $D \s \mbT \ts (2\de_0, 1-2\de_0) \ts (0,T)$ lies strictly inside the non-degenerate subdomain $\Om_{\de_0} \ts (0,T)$ where the equation \eqref{02.02.2} is uniformly parabolic, the propagation of smallness from measurable sets of positive measure (see, e.g., \cite[Theorem 1.1, p.~3]{Yang9} or \cite{Liu}) yields
	\begin{equation*}
		\int_{\Om}\vp^2(0)\df z \leq C\iint_{D} \vp^2 \df z\df t,
	\end{equation*}
	where $C > 0$ depends only on $\al$, $T$, $\de_0$, and $|D|$.  This completes the proof.
\end{proof}

\section{Appendix}\label{S4}

\begin{proof}[Proof of Theorem \ref{01.30.T1}]
	We prove this theorem by the following steps. 
	
	{\it Step 1}. Galerkin method. 
	
	Fix $m\in\N^*$. Denote 
	\begin{equation}\label{01.30.7}
		y^m(x,t)=\sum_{n=1}^m y_n^m(t)\Phi_n(x), 
	\end{equation}
	where $\Phi_n$ has been defined in Notation \ref{01.29.N1}, and  $y_n^m(t)$ satisfying the following equation
	\begin{equation}\label{01.30.8}
		\f{\df}{ \df t}y_n^m(t)+\la_n y_n^m(t)=f_n(t), \ n=1,\cdots, m, 
	\end{equation}
	and 
	\begin{equation}\label{01.30.9}
		y_n^m(0)=(y^0,\Phi_n)_{L^2(\Om)},\quad f_n(t)=(f,\Phi_n)_{L^2(\Om)}, \ n=1,\cdots, m. 
	\end{equation}
	It is obviously that 
	\begin{equation*}
		y_n^m(t)=y_n^m(0)e^{-\la_nt} +\int_0^t e^{-\la_n(t-s)}f_n(s)\df s, \ n=1,\cdots, m. 
	\end{equation*}
	Note that \eqref{01.30.8} is equivalent to 
	\begin{equation}\label{01.30.10}
		\begin{split}
			(\pt_ty^m,\Phi_n)_{L^2(\Om)}+(y^m, \Phi_n)_{H_\Ga^1(\Om;w)}=(f, \Phi_n)_{L^2(\Om)}, \ n=1,\cdots, m. 
		\end{split}
	\end{equation}
	
	{\it Step 2}. Energy estimate. 
	
	Multiplying \eqref{01.30.10} by $y_n^m(t)$, summing $n=1,\cdots, m$, then 
	\begin{equation*}
		\begin{split}
			(\pt_ty^m, y^m)_{L^2(\Om)}+(y^m, y^m)_{H_\Ga^1(\Om;w)}=(f,y^m)_{L^2(\Om)}. 
		\end{split}
	\end{equation*}
	Note that $(\pt_ty^m,y^m)_{L^2(\Om)}=\f{1}{2}\f{\df}{\df t}(y^m,y^m)_{L^2(\Om)}$, and 
	\begin{equation*}
		(f,y^m)_{L^2(\Om)}\leq \|f\|_{L^2(\Om)}\|y^m\|_{L^2(\Om)}\leq C\|f\|_{L^2(\Om)}\|y^m\|_{H_\Ga^1(\Om;w)}\leq C\|f\|_{L^2(\Om)}^2+\f{1}{2}\|y^m\|_{H_\Ga^1(\Om;w)}^2
	\end{equation*} 
	by Remark \ref{01.28.R2}, we get
	\begin{equation*}
		\begin{split}
			\f{\df}{\df t}\|y^m\|_{L^2(\Om)}^2+\|y^m\|_{H_\Ga^1(\Om;w)}^2\leq C\|f\|_{L^2(\Om)}^2, 
		\end{split}
	\end{equation*}
	integrating on $(0,t)$ with $t\in (0,T)$, therefore,
	\begin{equation}\label{01.30.11}
		\esssup_{t\in [0,T]}\|y^m(t)\|_{L^2(\Om)}^2+\|y^m\|_{L^2(0,T; H_\Ga^1(\Om;w))}^2\leq \|y^0\|_{L^2(\Om)}^2+C\|f\|_{L^2(Q)}^2, 
	\end{equation}
	where the constant $C>0$ depending only on $\al$. 
	
	Now, for each $v\in H_\Ga^1(\Om;w)$ with $\|v\|_{H_\Ga^1(\Om;w)}\leq 1$, writing $v=v^1+v^2$ with $v^1\in \Span \{\Phi_n\}_{n=1}^m$ and $v^2\bot \Phi_n, n=1,\cdots, m$, then 
	\begin{equation*}
		\begin{split}
			\lg\pt_ty^m,v\rg_{H_\Ga^{-1}(\Om;w), H_\Ga^1(\Om;w)}=(\pt_ty^m, v^1)_{L^2(\Om)}=(f,v^1)_{L^2(\Om)}-(y^m,v^1)_{H_\Ga^1(\Om;w)}, 
		\end{split}
	\end{equation*}
	and then 
	\begin{equation*}
		\begin{split}
			\|\pt_ty^m\|_{H_\Ga^{-1}(\Om;w)}\leq C\|f\|_{L^2(\Om)}+\|y^m\|_{H_\Ga^1(\Om;w)}
		\end{split}
	\end{equation*}
	by Remark \ref{01.28.R2} and $\|v^1\|_{H_\Ga^1(\Om;w)}\leq 1$. Hence, from \eqref{01.30.11}, we obtain 
	\begin{equation}\label{01.30.12}
		\|\pt_ty^m\|_{L^2(0,T; H_\Ga^{-1}(\Om;w))}\leq C\|y^0\|_{L^2(\Om)}+C\|f\|_{L^2(Q)}, 
	\end{equation}
	where the constant $C>0$ depends only on $\al$  and $T$. 
	
	{\it Step 3}. Approximation. 
	
	From \eqref{01.30.11} and \eqref{01.30.12}, there exists 
	\begin{equation*}
		z\in L^2(0,T; H_\Ga^1(\Om;w)), \mbox{ with } \pt_tz\in L^2(0,T; H_\Ga^{-1}(\Om;w)) 
	\end{equation*}
	such that 
	\begin{equation}\label{01.30.13}
		\begin{split}
			y^m
			&\ra z \mbox{ weak star in }L^\iy(0,T; L^2(\Om)),\\
			y^m
			&\ra z \mbox{ weakly in }L^2(0,T; H_\Ga^1(\Om;w)), \\
			\pt_ty^m
			&\ra \pt_tz \mbox{ weakly in } L^2(0,T; H_\Ga^{-1}(\Om;w)). 
		\end{split}
	\end{equation}
	Moreover, from \eqref{01.30.12} and \eqref{01.30.13}, we get
	\begin{equation}\label{01.30.14}
		\begin{split} 
			&\esssup_{t\in [0,T]}\|z(t)\|_{L^2(\Om)}^2+\|z\|_{L^2(0,T; H_\Ga^1(\Om;w))}^2+\|\pt_tz\|_{L^2(0,T; H_\Ga^{-1}(\Om;w))}\\
			&\leq C\|y^0\|_{L^2(\Om)}^2+C\|f\|_{L^2(Q)}^2, 
		\end{split}
	\end{equation}
	where the constant $C>0$ depending only on $\al$ and $T$. And 
	\begin{equation}\label{01.30.15}
		z\in C([0,T]; H_\Ga^{-1}(\Om;w)). 
	\end{equation}
	
	{\it Step 4}. $z$ is a weak solution of \eqref{01.08.1}. 
	
	Let $k\in\N^*$, and 
	\begin{equation}\label{01.31.4}
		\psi=\sum_{n=1}^k \psi_n(t)\Phi_n(x)\in C^2([0,T]; H_\Ga^1(\Om;w)), 
	\end{equation}
	where $\psi_n(t)\ (n=1,\cdots,)$ is smooth on $[0,T]$, then, multiplying \eqref{01.30.10} by $\psi_n(t)$, summing $n=1,\cdots, k$, for all $m\geq k$, we have 
	\begin{equation*}
		(\pt_ty^m, \psi)_{L^2(\Om)}+(y^m, \psi)_{H_\Ga^1(\Om;w)}=(f^m, \psi)_{L^2(\Om)}, \ n=1,\cdots, m, 
	\end{equation*} 
	where $f^m=\sum_{n=1}^m (f,\Phi_n)_{L^2(\Om)}$, 
	and hence
	\begin{equation}\label{01.31.1}
		\int_0^T\lg \pt_ty^m,\psi\rg_{H_\Ga^{-1}(\Om;w), H_\Ga^1(\Om;w)}\df t+\iint_Q \nabla y^m\cdot A\nabla \psi\df z\df t=\iint_Q f^m\psi\df z\df t. 
	\end{equation}
	Therefore, from \eqref{01.30.13}, we get
	\begin{equation}\label{01.31.2}
		\int_0^T \lg \pt_tz, \psi\rg_{H_\Ga^{-1}(\Om;w), H_\Ga^1(\Om;w)}\df t+\iint_Q \nabla z\cdot A\nabla \psi\df z\df t=\iint_Q f\psi\df z\df t
	\end{equation}
	for all $\psi\in C^2([0,T]; H_\Ga^1(\Om;w))$. 
	Note that $C^2([0,T]; H_\Ga^1(\Om;w))$ is dense in $L^2(0,T; H_\Ga^1(\Om;w))$, hence \eqref{01.31.2}   hold for all $\psi\in L^2(0,T; H_\Ga^1(\Om;w))$. This implies that 
	\begin{equation*}
		\lg \pt_tz, v\rg_{H_\Ga^{-1}(\Om;w), H_\Ga^1(\Om;w)}+(z,v)_{H_\Ga^1(\Om;w)}=(f,v)_{L^2(\Om)}.
	\end{equation*}
	i.e., Definition \ref{01.30.D2} (i) holds. 
	
	Finally, for each $\psi$ defined in \eqref{01.31.4}  with $\psi(T)=0$, from \eqref{01.30.15} and \eqref{01.31.2}, we get
	\begin{equation}\label{01.31.3}
		\begin{split}
			-\iint_Q z\pt_t\psi\df z\df t+\iint_Q\nabla z\cdot A\nabla \psi\df z\df t=\iint_Q f\psi\df z\df t+\lg z(0),\psi(0)\rg_{H_\Ga^{-1}(\Om;w), H_\Ga^1(\Om;w)}. 
		\end{split}
	\end{equation}
	Similarly, from \eqref{01.31.1}, we get
	\begin{equation*}
		-\iint_Q y^m\pt_t\psi\df z\df t+\iint_Q \nabla y^m \cdot A\nabla \psi\df z\df t=\iint_Q f^m\psi\df z\df t+(y^m(0),\psi(0))_{L^2(\Om)}, 
	\end{equation*}
	this, together with \eqref{01.30.13}, we obtain 
	\begin{equation*}
		-\iint_Qz\pt_t\psi\df z\df t+\iint_Q\nabla z\cdot A\nabla\psi\df z\df t=\iint_Q f\psi\df z\df t+(y^0, \psi(0))_{L^2(\Om)}. 
	\end{equation*}
	Hence, 
	\begin{equation*}
		z(0)=y^0
	\end{equation*}
	according to \eqref{01.31.3}. This prove Definition \ref{01.30.D2} (ii). 
	
	{\it Step 5}. Uniqueness.  
	
	Denote $\xi=z-y$. Then $\xi$ is a weak solution of  \eqref{01.08.1} with respect to $(y^0=0, f=0)$. From Definition \ref{01.30.D2} (i),  we get
	\begin{equation*}
		\f{\df}{\df t}\|\xi\|_{L^2(\Om)}^2+\|\xi\|_{H_\Ga^1(\Om;w)}^2=0, 
	\end{equation*}
	hence, $\xi=0$. This proves $z=y$. 
	
	{\it Step 6}. Improved regularity. 
	
	Let $y^0\in H_0^1(\Om;w)$. Multiplying \eqref{01.30.10} by $\f{\df}{\df t}y_n^m$, summing $n=1,\cdots,m$, we get
	\begin{equation*}
		\begin{split}
			(\pt_ty^m,\pt_ty^m)_{L^2(\Om)}+(y^m,\pt_ty^m)_{H_\Ga^1(\Om;w)}=(f,\pt_ty^m)_{L^2(\Om)}, 
		\end{split}
	\end{equation*}
	and then
	\begin{equation*}
		\|\pt_ty^m\|_{L^2(\Om)}^2+\f{\df}{\df t} \|y^m\|_{H_\Ga^1(\Om;w)}^2\leq \|f\|_{L^2(\Om)}^2. 
	\end{equation*}
	Hence, 
	\begin{equation*}
		\esssup_{t\in [0,T]} \|y^m\|_{H_\Ga^1(\Om;w)}^2+\|\pt_ty^m\|_{L^2(Q)}^2\leq \|f\|_{L^2(Q)}^2+\|y^m(0)\|_{H_\Ga^1(\Om;w)}^2\leq \|f\|_{L^2(Q)}^2+\|y^0\|_{H_\Ga^1(\Om;w)}^2. 
	\end{equation*}
	This, together with \eqref{01.30.13}, we obtain 
	\begin{equation}\label{01.31.5}
		\esssup_{t\in [0,T]}\|y\|_{H_\Ga^1(\Om;w)}^2+\|\pt_ty\|_{L^2(Q)}^2\leq \|f\|_{L^2(Q)}^2+\|y^0\|_{H_\Ga^1(\Om;w)}^2. 
	\end{equation}
	From this, we get
	\begin{equation}\label{01.31.6}
		\|\mcA y\|_{L^2(Q)}\leq \|f\|_{L^2(Q)}+\|\pt_ty\|_{L^2(Q)}\leq 2\|f\|_{L^2(Q)}+\|y^0\|_{H_\Ga^1(\Om;w)}. 
	\end{equation}

	Finally, choosing $\zeta=\zeta(r )\in C^\iy(\R), 0\leq \zeta\leq 1$ such that 
	\begin{equation*}
		\zeta=0 \mbox{ for } r <2\de_0,\quad  \zeta=1 \mbox{ for }r \geq 3\de_0, \quad |\zeta'|\leq C\de_0^{-1}, \quad |\zeta''|\leq C\de_0^{-2}, 
	\end{equation*}
	where the constants $C>0$ are absolute. 
	
	Since $h=\zeta y$ is the solution of the following system
	\begin{equation*}
		\begin{cases}
			\mcA h=\zeta f-\zeta \pt_ty-y\Div(A\nabla\zeta)-2\nabla \zeta \cdot A\nabla y, &\mbox{in }\Om_{\de_0},\\
			h=0, &\mbox{on }\pt\Om_{\de_0}, 
		\end{cases}
	\end{equation*}
	this is a uniformly elliptic equation. From \cite[Theorem 1 (p. 327) in Chapter 6.3.1, and Theorem 4 (p. 334) Chapter 6.3.2]{Evans}, we obtain 
	\begin{equation*}
		\|h\|_{H^2(\Om_{\de_0})}\leq C\left(\|f\|_{L^2(\Om_{\de_0})}+\|\pt_ty\|_{L^2(\Om_{\de_0})}+\|y\|_{H_\Ga^1(\Om;w)}\right),
	\end{equation*}
	where the constant $C>0$ depending only on $\al$ and $\Om_{\de_0}$. Hence, from \eqref{01.30.14} and \eqref{01.31.5}, we have 
	\begin{equation}\label{01.31.7}
		\begin{split} 
			\|y\|_{L^2(0,T; H^2(\Om_{4\de_0}))}
			&\leq C\left(\|f\|_{L^2(Q)}+\|\pt_ty\|_{L^2(Q)}+\|y\|_{L^2(0,T; H_\Ga^1(\Om;w))}\right) \\
			&\leq C\left(\|f\|_{L^2(Q)}+\|y^0\|_{H_\Ga^1(\Om;w)}\right), 
		\end{split} 
	\end{equation}
	where the constant $c>0$ depending only on $\al, T$ and $\Om_{\de_0}$. 
	
	Combining \eqref{01.30.14}, \eqref{01.31.5}, \eqref{01.31.6} and \eqref{01.31.7}, we get \eqref{01.30.6}. This complete the proof of this theorem. 
\end{proof}

\end{document}